\documentclass[11pt]{article}
\usepackage[numbers,sort&compress]{natbib}
\usepackage{enumerate}
\usepackage{amscd}
\usepackage{amsmath}
\usepackage{latexsym}
\usepackage{amsfonts}
\usepackage{setspace}
\usepackage{amssymb}
\usepackage{amsthm}
\usepackage{verbatim}
\usepackage{mathrsfs}
\usepackage{enumerate}
\usepackage[hypertexnames=false]{hyperref}
\usepackage[utf8]{inputenc}
\usepackage{amsmath, amssymb, pgfplots}
\pgfplotsset{compat = newest, width = 12cm, height =12cm}
\usepackage{tikz}
\usepackage{caption}

\theoremstyle{plain}\newtheorem{theorem}{Theorem}[section]
\theoremstyle{plain}
\theoremstyle{plain}
\theoremstyle{definition}
\theoremstyle{definition}\newtheorem{remark}{Remark}[section]
\newtheorem{definition}{Definition}[section]
\newtheorem{proposition}{Proposition}[section]
\newtheorem{lemma}{Lemma}[section]
\newtheorem{corollary}{Corollary}[section]

\usepackage{xcolor}

\allowdisplaybreaks

\numberwithin{equation}{section}
\title{On the well-posedness of 1D isentropic degenerate Navier-Stokes system }
\author{Quansen Jiu\footnote{School of Mathematical Sciences, Capital Normal University, Beijing, 100048, P. R. China. Email: jiuqs@cnu.edu.cn}~~~\,\,\,\,Zhiheng Xiang\footnote{School of Mathematical Sciences, Capital Normal University, Beijing, 100048, P. R. China. Email: 2260501026@cnu.edu.cn}~~~\,\,\,\,Qinyu Zhang\footnote{School of Mathematical Sciences, Capital Normal University, Beijing, 100048, P. R. China. Email: 2250501014@cnu.edu.cn}}

\begin{document}
	\maketitle
	\begin{abstract}
		In this paper, we consider the Cauchy problem for the one-dimensional isentropic compressible Navier-Stokes system with degenerate viscosity  and far-field vacuum. On the one hand, it is shown that when the initial density decays slowly at far fields, the problem under consideration admits a unique global regular solution, which improves the previous results obtained in \cite{MR4466662}. On the other hand, it is proved that when the initial density decays sufficiently fast at far fields, there will be no regular solutions to the problem under consideration. More precisely, the $L^2$-norm of the velocity of a regular solution (if exists) will blow up instantaneously if the initial density decays sufficiently fast at far fields. The corresponding decay rates of the initial density  will be presented in remarks below the main theorems (see Remarks \ref{remark1-3} and \ref{remark1-4} for more details). To the best of our knowledge, the blow-up result on the $L^2$-norm of the velocity is the first one for the isentropic compressible Navier–Stokes system with degenerate viscosity and far-field vacuum, which improves the result in \cite{MR3925527} in which the viscosity is a constant and the density has compact support.
	\end{abstract}	
	
	
	\section{Introduction}
	In this paper, we consider the Cauchy problem for the one-dimensional isentropic compressible Navier-Stokes system, which reads as
	\begin{align}
		\begin{cases}
			\rho_\tau + (\rho u)_y = 0, \\
			\rho u_\tau + \rho u u_y + p_y - (\mu(\rho) u_y)_y = 0.
		\end{cases}\label{eq:N_S_system}
	\end{align}
	Here $\rho=\rho(y,\tau)$, $u=u(y,\tau)$ and $p=A\rho^\gamma$ denote the density, velocity and  pressure respectively, where $\gamma>1$ is the adiabatic exponent and $A>0$ is the entropy constant. The viscosity $\mu=\mu(\rho)$ depends on the density, which is  given by
	\begin{align}\label{1.4}
		\mu(\rho)=\alpha\rho^\delta,
	\end{align}
	where $\alpha>0$ is a constant. Without loss of generality, we set $\alpha = 1$.

	The initial conditions and far-field behaviors are imposed as:
	\begin{align}
		(\rho(0,y),u(0,y))&=(\rho_0,u_0)(y), \\
		(\rho(\tau,y),u(\tau,y))&=(0,0) \quad as \; |y| \to \infty.\label{1.3}
	\end{align}

	When the viscosity is a constant ($\delta=0$ in \eqref{1.4}) or non-degenerate ($\mu(\rho) \geq\underline{\mu}>0$), there have been  a number of studies on the well-posedness of strong or classical solutions to systems \eqref{eq:N_S_system}. For the non-vacuum case, see \cite{MR637519,Nash1962,Serrin1959,MR468593,Kanel1968,ChenMiaoZhang2010,Danchin2000,Haspot2011} and references therein. If the  vacuum is permitted, it is hard to understand the behavior of the velocity field near the vacuum. The major breakthrough for large data was achieved by Lions \cite{Lions1998}, who proved the global existence of finite-energy weak solutions in 3D for the adiabatic exponent $\gamma \geq \frac{9}{5}$. This restriction was later weakened to $\gamma > \frac{3}{2}$ by Feireisl, Novotný and Petzeltová \cite{FeireislNovotnyPetzeltova2001} and further to $\gamma > 1$ by Jiang and Zhang \cite{JiangZhang2001} for the spherically symmetric case.	The local well-posedness is duo to Cho, Choe, and Kim \cite{MR2038120} and Cho and Kim \cite{MR2223483} under a suitable compatibility condition on the initial data.
	Global well-posedness of strong solutions to the isentropic compressible Navier-Stokes equations, with small energy but allowing large oscillations and vacuum was first proved by Huang, Li and Xin \cite{MR2877344} and later generalized by the authors in \cite{HuangLi2018ARMA,MR4429416,WenZhu2017SIAM,Wen2025Scaling} and so on.

	For the density-dependent viscosities, which corresponds to $\delta>0$ in \eqref{1.4}, system \eqref{eq:N_S_system} has attracted considerable attention in recent years. When $\inf \rho_0(x) >0$, significant progress has been made on the global well-posedness of classical solutions to the Cauchy problem for \ref{eq:N_S_system}, including the results by Burtea and Haspot \cite{MR4105353}, Constantin et al. \cite{MR4049919}, Dou and Jiu \cite{MR3114203}, Haspot \cite{MR3867213}, Kang and Vasseur \cite{MR4113341}, and Mellet and Vasseur \cite{MR2368905}, Yang and Zhu\cite{MR1936794} for one-dimensional flows with arbitrarily large initial data. However, in the presence of vacuum, the uniform elliptic structure is lost which raises the difficulty to obtain higher order estimates. Bresch and Desjardins \cite{BreschDesjardins2003},\cite{MR2296806} introduced a remarkable  mathematical entropy function  (BD entropy) defined by  $\lambda (\rho )$ and $\mu (\rho )$ satisfying
	\begin{align}\label{1.5}
		\lambda(\rho)=2(\mu'(\rho)\rho-\mu(\rho)),
	\end{align}
	which offers an estimate $\mu'(\rho)\nabla\sqrt{\rho}\in L^\infty([0,T];L^2(\mathbb{R}^d)) \;for \; any\; d\geq 1 $. This observation  is of significance for further investigations of the isentropic Navier–Stokes system with degenerate viscosity and their related models, see Bresch and Desjardins \cite{BreschDesjardinsLin2003}, Bresch, Gisclon and Lacroix-Violet \cite{MR3961293}, Bresch, Vasseur and Yu \cite{MR4404790}, Guo, Jiang and Xie\cite{MR2463800}, Guo, Jiu and Xin\cite{MR2377283}, Jiu and Xin \cite{ MR2393280}, Li, Li and Xin \cite{MR2549148}, Lions \cite{Lions1998}, Li and Xin\cite{LiXin2015} Vasseur and Yu \cite{MR3573976} and so on. Subsequently, the following results can be established independently of the BD entropy, see Li and Li\cite{MR4896353}, Yang and Zhao \cite{MR1929151}, Yang and Zhu \cite{MR1936794}, Zhang and Fang \cite{MR2259332} and so on. In particular, Li, Pan, and Zhu \cite{MR4011697} applied a renormalization approach and constructed local classical solutions to the three-dimensional isentropic Navier–Stokes system with density-dependent viscosity and far-field vacuum. In \cite{MR4011697}, if $\rho>0$, the momentum equation is reformulated as
	\begin{align}\label{1.6}
		u_t+u \cdot \nabla u +\rho^{\delta-1}Lu =- \frac{A\gamma}{\gamma-1}\rho^{\gamma-1} +\frac{\delta}{\delta-1} \nabla \rho^{\delta-1} \cdot \mathbb{S}(u),
	\end{align}
	where $Lu$ and $\mathbb{S}(u)$ are given by
	$$Lu=-\alpha\Delta u-(\alpha+\beta)\nabla \operatorname*{div} u,$$ $$\mathbb{S}(u)=\alpha(\nabla u+(\nabla u)^\top)+\beta\,\operatorname{div}u\,\mathbb{I}_d.$$
	Further studies are referred to \cite{MR4340224,XinZhu2021}.
	
	In contrast to the well-posedness theory, vacuum may lead to the breakdown of the classical solutions. When the viscosity is a constant, Xin \cite{MR1488513} proved that the compressible Navier--Stokes system may blow up in finite time with compactly supported initial density, which was later extended by Rozanova to rapidly decaying initial densities and by Xin and Yan \cite{MR3063918} to initial densities containing isolated mass group. Li, Wang and Xin \cite{MR3925527}  proved that the $L^2$-integrability of the velocity is lost immediately, if the initial density has compact support. In addition, Li and Xin \cite{LiXin2020,LiXin2022} investigated the propagation of the boundedness of entropy and the $L^2$- integrability of the velocity for the one-dimensional Navier-Stokes-Fourier system when the initial density  decays at an appropriate rate at infinity. In particular, for the algebraically decaying initial densities of the form $\rho_0(y)=(1+y^2)^{-\ell/2}$, the required decay condition is $\ell \leq 2$. On the other hand, Li and Xin
	\cite{LiXin2024} further proved that, for the heat-conductive
	compressible Navier--Stokes equations, the entropy loses its uniform boundedness instantaneously, when
	$\ell>2$, under suitable assumptions on the initial data. Recently, Jiu and Zhang \cite{JiuZhang2026} proved that the $L^2$-integrability of the velocity may be also lost immediately if the initial density decays fast for the one dimensional isentropic compressible Navier-Stokes equations. In particular, for the algebraically decaying initial densities, the required decay condition is $\ell > 2$. For the case of degenerate viscosities, Jiu, Wang, and Xin \cite{MR3360663} demonstrated that the blow-up phenomenon may happen even when the initial density has no compact support. Moreover, Xin and Zhu \cite{MR4340224} established finite time blow up for 3D degenerate viscosity with hyperbolic singularity set. Further studies are referred to \cite{MR4333113}. Motivated by the results for rapidly decaying initial densities in the constant-viscosity case, a natural question raised by Xiang is whether the decay rate of the initial density at infinity dictates the \(L^2\)-integrability of the velocity.

	In this paper, we consider the Cauchy problem \eqref{eq:N_S_system}-\eqref{1.3}. Our first result is to  prove the global well-posedness of \eqref{eq:N_S_system}-\eqref{1.3} for $\delta \in (0,1] $ and large initial data with density decaying slowly at far fields.  Our second result is to prove that if the initial density decays sufficiently fast at far fields, the $L^2$-norm of the velocity of a regular solution (if exists) will blow up instantaneously, which implies that the non-existence of the regular solutions in general, especially when the density decays fast at far fields. Our results show that the decay rates of the density at far fields will have effects on the well-posedness of a regular solution to the Cauchy problem \eqref{eq:N_S_system}-\eqref{1.3}. Here the definition of a regular solution is as follows.
	\begin{definition}
		Given a positive time \(T \in (0,\infty)\), a pair \((\rho, u)\) is called a regular solution to the problem \eqref{eq:N_S_system}--\eqref{1.3} on \((0,T)\times \mathbb{R}\) if it satisfies \eqref{eq:N_S_system} for a.e. $(t,x)\in (0,T)\times \mathbb{R}$ and the  following regularities hold:
		\begin{equation}\label{def:regular solution}
			\begin{aligned}
				\rho \in& L^\infty([0,T];H^1(\mathbb{R})), \quad \rho_y \in L^\infty([0,T];L^\infty(\mathbb{R})),\\
				&\rho_\tau \in L^\infty([0,T];L^2(\mathbb{R}))\cap L^2([0,T];H^1(\mathbb{R})),\\
				u \in L^\infty([0,T];&H^1(\mathbb{R}))\cap L^2([0,T];H^2(\mathbb{R})), \quad u_\tau \in L^\infty([0,T];L^2(\mathbb{R})). 				
			\end{aligned}
		\end{equation}
	\end{definition}

	Our main results are stated as follows. 	
	\begin{theorem}[Local well-posedness]\label{thm1}
		Let
		\begin{align}\label{1.13}
			0<\delta\leq 1,\quad \gamma>1.
		\end{align}
		Assume that
		\begin{align}\label{1.14}
			\rho_0\in L^1(\mathbb{R})\cap L^\infty(\mathbb{R}), \quad (\rho_0^{\delta-1})'\in L^\infty(\mathbb{R}),\quad u_0\in H^1(\mathbb{R}).
		\end{align}
		Then, for some $T>0$, the Cauchy problem \eqref{eq:N_S_system}-\eqref{1.3} admits a unique local regular solution $(\rho,u)$ in $[0,T]\times \mathbb{R}$, as defined in Definition 1.1.
	\end{theorem}
	
	\begin{theorem}[Global well-posedness]\label{thm2}
		Under the assumptions of Theorem \ref{thm1}, assume that $\gamma\geq \frac{3\delta+1}{2}$, it holds that
		
		(i) for any $T\in(0,\infty)$, the Cauchy problem \eqref{eq:N_S_system}-\eqref{1.3} admits a unique regular solution $(\rho,u)$ in $[0,T]\times \mathbb{R}$ as defined in definition1.1;
		
		(ii) if
		\begin{align}
			\begin{aligned}\label{1.15}
				\rho_0&^\frac{4\delta-7}{2}(\rho_0')^{2}\in L^2(\mathbb{R}) ,\quad \rho_0^\frac{4\delta-5}{2} \rho_0'' \in L^2(\mathbb{R}) ,\\
				&\quad \rho_0^{-\frac{\delta}{2}}u_0' \in L^2(\mathbb{R}) , \quad \rho_0^\frac{\delta-2}{2}u_0'' \in L^2(\mathbb{R}),
			\end{aligned}
		\end{align}
		then, ($\rho$,u) has the additional regularities
		\begin{align}\label{regular solution: higher regularity}
			\begin{aligned}
				&\rho_{yy} \in L^\infty ([0,T];L^2(\mathbb{R})), \quad \rho_{y\tau} \in L^\infty([0,T];L^2(\mathbb{R})),\\
				u_{y} \in L^\infty&([0,T];H^1(\mathbb{R}))\cap L^2([0,T];H^2(\mathbb{R})), \quad \rho^\frac{\delta}{2} u_{y\tau} \in L^2([0,T];L^2(\mathbb{R})).
			\end{aligned}
		\end{align}
	\end{theorem}
	\begin{remark}
		In \cite{MR4466662}, Cao, Li and Zhu obtained global well-posendess for Cauchy problem of \eqref{eq:N_S_system}-\eqref{1.3} in the case $\max\{\frac{2}{3},2-\gamma\}\le \delta \le 1$. Nevertheless, the global well-posedness in the case $0<\delta\leq \max\{\frac{2}{3},2-\gamma\}$ remains unsolved. Theorem \ref{thm1} holds for whole $\delta \in (0,1] $ and extends the one obtained in \cite{MR4466662}.	
	\end{remark}

	\begin{remark}\label{remark1-3}
		The conditions \eqref{1.14} and \eqref{1.15} implies the restrictions on  decay rates of the initial density at far fields. If the initial density decays to zero at infinity at an algebraic rate, namely,
		\begin{align}\label{Nov25-1}
			\rho_0 = (1+y^2)^{-\ell/2},
		\end{align}
		then, in view of  \eqref{1.14}, it is required that
		\begin{equation}\label{Nov25-2}
			1< \ell \leq \frac{1}{1-\delta},
		\end{equation}
		while in view of \eqref{1.15}, it is required that
		\[
		1 < \ell  \leq \frac{3}{3-2\delta}.
		\]
	\end{remark}

	Intuitively, when the density decays sufficiently fast at far field, the dissipative effect will be weaken as the viscosity vanishes, allowing the convective term to dominate. Consequently, the solution may also exhibit a blow-up phenomenon analogous to that in the compactly supported case. We will prove that  the $L^2$-norm of the velocity will indeed blow up instantaneously if the density decays sufficiently fast, which improves the results in \cite{MR3925527}.
	
	For $y \geq R_0$, we define
	\begin{align}\label{tail mass H definition}
		H(y)
		=
		\int_y^\infty
		\rho_0 (s)\,ds,
	\end{align}
	\begin{align}\label{lambda and tail ratio definition}
		\lambda_0(y)
		=
		-\frac{\rho_{0y}(y)}{\rho_0(y)},
		\qquad
		\mathfrak r_0(y)
		=
		\frac{\rho_0(y)}{H(y)},
	\end{align}
	and
	\begin{align}\label{initial right tail momentum definition}
		\mathcal M_0(y)
		=
		\int_y^\infty
		\rho_0(s)u_0(s)\,ds.
	\end{align}
	
	The following result shows that the $L^2$-norm of the velocity will blow up instantaneously  	if the density decays sufficiently fast.
	
	\begin{theorem}[Non-existence of regular solutions]
		\label{thm:nonexistence-degenerate}
		Assume that
		\begin{align}\label{rho0 regularity}
			\rho_0\in H^2(\mathbb R),\qquad
			\rho_0(y)>0,\quad \forall\,y\in\mathbb R, \qquad
			\lim_{|y|\to\infty}\rho_0(y)=0,
		\end{align}
		\begin{align}\label{tail regularity comparison}
			\frac12\lambda_0(y)
			\leq
			\mathfrak r_0(y)
			\leq
			C_0\lambda_0(y),
			\qquad
			y\geq R_0,
		\end{align}
		and
		\begin{align}\label{initial right tail momentum sign}
			\mathcal M_0(y)\geq0,
			\qquad
			y\geq R_0.
		\end{align}
		Assume further that there exist $m\in(0,1)$ and $C_1>0$ such that
		\begin{align}\label{eq:assumption-singular-Hopf}
			y^{\frac{5-m}{2}}\rho^{1-\delta}_0(y)
			\leq C_1 (1+y d_0(y))
			\qquad
			y\geq R_0,
		\end{align}
		where $d_0(y)=2\mathfrak r_0(y) - \lambda_0(y)$.
		
		Then  the Cauchy problem \eqref{eq:N_S_system}-\eqref{1.3} admits no regular solutions. More precisely, the $L^2$-norm of the velocity of a regular solution (if exists) will blow up instantaneously, that is, for any $t>0$, $u\notin L^2(0,t;L^2(\mathbb R))$.
		
	\end{theorem}

	\begin{remark}\label{remark1-4}
		The main restrictions on  decay rates of the initial density in Theorem \ref{thm:nonexistence-degenerate}  lie in \eqref{eq:assumption-singular-Hopf}.  Some examples of initial densities are given below:
		\begin{align}\label{Nov1120-1}
			\rho_0(y)=(1+y^2)^{-\ell/2},
			\qquad \ell>\frac{2}{1-\delta}.
		\end{align}			
		\begin{align*}
			\rho_0(y)=e^{-(1+y^2)^{p/2}},
			\qquad p>0.
		\end{align*}	
		It is remarked that when $\delta=0$, which corresponds to the constant viscosity, the decay rates in \eqref{Nov1120-1} is same as that in \cite{MR2393280}.
		
		For each of the above admissible density profiles, we can choose a nontrivial non-negative initial velocity $u_0\in C_c^\infty(\mathbb R)$ such that
		\begin{align*}
			supp\; u_0 \subset [a,b], \qquad R_0<a<b.
		\end{align*}
	\end{remark}
	Then the initial data $(\rho_0,u_0)$ constructed above satisfies the assumptions of Theorem \ref{thm:nonexistence-degenerate}.
	
	\begin{remark}\label{remark1-10}
		There is a gap $\frac{1}{1-\delta}<\ell\le \frac{2}{1-\delta}$ between \eqref{Nov25-1}-\eqref{Nov25-2} and \eqref{Nov1120-1}.  it remains unsolved whether there exists a regular solution to the Cauchy problem \eqref{eq:N_S_system}--\eqref{1.3} for the initial density $\rho_0(y)=(1+y^2)^{-\ell/2}$ with $\frac{1}{1-\delta}<\ell\le \frac{2}{1-\delta}$.
		
	\end{remark}
	\begin{remark}\label{remark1-5}
		Theorem \ref{thm:nonexistence-degenerate} addresses the isentropic compressible Navier-Stokes equations with degenerate viscosity and far-field vacuum, which extends the results in \cite{MR3925527} in which the constant viscosity and the density with compact support are investigated. Also,  Theorem \ref{thm:nonexistence-degenerate} implies  the non-existence of the regular solutions to the Cauchy problem \eqref{eq:N_S_system}-\eqref{1.3} if the density decays fast at far fields, as in Remark  \ref{remark1-4}.  However, to the best of our knowledge, it remains an open problem to identify a suitable function space in which the Cauchy problem \eqref{eq:N_S_system}--\eqref{1.3} admits a unique global solution, particularly when the density decays rapidly in the far field. This is an interesting question for future investigation.
		
	\end{remark}
	
	The main approaches of our proof are introduced  as follows.
	
	To prove Theorem \ref{thm1}, we will apply the standard Banach's fixed point theorem. Since the initial density is strictly positive at
	every finite point but may tend to zero as $|y|\to\infty$, we do not
	introduce a uniform positive lower bound for the initial density. Instead, we adapt a new viscosity
	only in the highest-order term in the velocity equation so that
	the second-order operator has a strictly positive coercivity constant at
	the approximation level (see \eqref{eq:ns1}).
	
	Our proof of Theorems\ref{thm2} will be carried out in mass coordinates and can be turned back the Eulerian coordinates if the density keeps positive (see  \cite{MR1766564}).  The mass coordinates are defined as
	\begin{align}\label{1.7}
		x=\int_{-\infty}^{y}\rho(\xi,\tau)\,d\xi,\quad t=\tau.
	\end{align}
	
	Then, \eqref{eq:N_S_system} can be written as
	\begin{align}
		\begin{cases}
			\rho_t + \rho^2u_x = 0, \\[6pt]
			u_t + p_x - (\rho^{\delta+1}u_x)_x = 0.
		\end{cases}
		\label{eq:ns}
	\end{align}
	The initial density we are concerned with  satisfy: $\rho_0>0$,  $\rho_0 \to 0$ as $|x| \to \infty$  and $\|\rho_0\|_{L^1}<+\infty$  in Eulerian coordinates, which means that the total mass is finite. Therefore, the whole space $\mathbb{R}$ in Eulerian coordinates will be transformed into a bounded interval $[0, m_0]$ in Lagrangian coordinates, where $m_0 = \|\rho_0\|_{L^1}$. The initial data is
	\begin{align}\label{1.9}
		(\rho(0,x),u(0,x))=(\rho_0,u_0)(x),
	\end{align}
	and boundary conditions of \eqref{eq:ns} are given by
	\begin{align}\label{1.9+}
		(\rho,u)=(0,0) \quad on\; x=0, m_0.
	\end{align}	
	The  effective velocity is defined as
	$$
	v=u+\frac{1}{\delta}\rho_x^\delta,
	$$
	which satisfies
	\begin{align}\label{1.10}
		v_t+p_x=0.
	\end{align}
	As demonstrated in Section 3, even in the absence of estimates for the first-order derivatives of \(u\), by combining \eqref{eq:ns} and \eqref{1.10}, one can still obtain \(L^\infty\) estimates for \(u\) and \(v\) through the \(L^{2p}\) estimates of \(u\) and \(v\) with $p\ge 2$. This directly yields \(L^\infty\) estimates  for \(\rho_x\), even when no derivative estimates of \(u\) are available. Then using momentum equation, one can obtain $u\in L^\infty(0,T; H^1)$, which will deduce the lower and upper bound of the density. Subsequently, to establish higher-order derivative estimates for the velocity \(u\) and the density $\rho$. The general idea is to derive derivative estimates for the effective velocity \(v\). However,   the \(L^2-\)estimates for the derivatives of \(v\) from \eqref{1.10} leads to requirement of a higher derivatives of the density. To overcome this difficulty, we observe that, by the definition of \(v\), \eqref{1.10} can be reformulated as
	\begin{align}\label{1.11}
		v_t=-\gamma\rho^{\gamma-\delta}(v-u),
	\end{align}
	by solving the ordinary differential equation for \(v\) derived from \eqref{1.10}, we can obtain the \(L^\infty([0,T];H^1)\) estimate for \(v\).  Based on these estimates, combining the \(L^2\) estimate of \(u_x\), we can directly obtain the corresponding estimates for the higher-order derivatives of the velocity and the density, as required in local well-posedness in Theorem \ref{thm1}.
	
	We will prove Theorem \ref{thm:nonexistence-degenerate} by applying the particle Lagrangian coordinates and  contradiction argument. Motivated by the approach of Li and Xin \cite{LiXin2024}, we  transform the far-field vacuum into a finite boundary and then exploit a Hopf-type lemma to deduce a contradiction. The transformation used in this paper is $z=z(x):=x^{-\frac{1}{2}}$, which maps the far-field vacuum $x=+\infty$ to the finite boundary $z=0$. In addition, $z=x^{-\frac{1}{2}}$ ensures that $z(x) \notin L^2(R_0,\infty)$, with $R_0>0$ some constant.
	
	On the other hand, the momentum equation yields a parabolic equation for $\mathcal{M}(x,t) = \int_x^\infty \varrho_0(s)v(s,t) ds$ with a strictly positive pressure source. By the maximum principle, this allows us to propagate the positivity of $\mathcal{M}(x,t)$ for all sufficiently large $x$, provided that $\mathcal{M}_0 = \mathcal{M}(x,0) \ge 0$ for $x \ge R_0$ with $R_0$ some positive constant. We then normalize $\mathcal{M}$ by setting $\Phi(x,t) = \frac{\mathcal{M}(x,t)}{H(x)}$, which satisfies
	\begin{align}\label{Phi eq}
		\Phi_t
		-
		\frac{\mu(\varrho)}{J\varrho_0}
		\left(
		\Phi_{xx}-d_0\Phi_x
		\right)
		=
		\frac{\varrho^\gamma}{H}.
	\end{align}
	The condition $\tau_0 \ge \frac{1}{2}\lambda_0$ in \eqref{tail regularity comparison} guarantees $d_0 = 2\mathfrak{r}_0(x) - \lambda_0(x) \ge 0$.
	
	Using the change of variables, $z=z(x)$, $W(z,,t)=\Phi(x,t)$, it yields
	\begin{align*}
		-W_{zz} + A(z,t)W_t + B(z,t)W_z = F(z,t) > 0,
	\end{align*}
	where  the coefficient functions
	$
	B(z,t)\leq0,
	\
	Az^m\le C_1(-B)
	$
	for some $m\in(0,1)$, an absolute constant $C_1>0$ and the source term $F(z,t)>0$ follows from \eqref{Phi eq}.
	Notice that the ratio $A(z,t)/(-B(z,t))$ may not be uniformly bounded near $z=0$, it may become singular as $z\to0^+$.
	To accommodate this possible singularity, we impose the following additional condition:
	\begin{align*}
		x^{\frac{5-m}{2}}\varrho_0(x)^{1-\delta}
		\le C_1(1+xd_0(x)),
		\qquad x\ge R_0,
	\end{align*}
	for some $m\in(0,1)$ and $C_1>0$, which is \eqref{eq:assumption-singular-Hopf} in Eulerian coordinates.
	Under the compactification \(z=x^{-1/2}\), this condition takes the form
	\begin{align*}
		Az^m\le C(-B),
	\end{align*}
	which allows $A/(-B)$ to grow at most like $z^{-m}$ and this structure enables us to establish a Hopf-type lemma (Proposition \ref{lem:hopf}) to obtain $\frac{\mathcal{M}(x,t)}{H(x)} \gtrsim z(x)$ for every fixed $t\in (0,T_*)$ and sufficiently large $x$. It concludes that $\frac{\mathcal M(x,t)}{H(x)}\notin L^2(R_0,\infty)$ due to the fact $\mathcal Z\notin L^2(R_0,\infty)$. On the other hand, we define a new operator
	$
	(\mathcal Tf)(x)
	=
	\frac1{H(x)}
	\int_x^\infty
	\varrho_0(s)f(s)\ ds.
	$
	We will prove that the operator is bounded on $L^2(R_0,\infty)$ under the  condition
	$\mathfrak r_0\leq C_0\lambda_0$ in \eqref{tail regularity comparison}. Since
	$
	\frac{\mathcal M}{H}
	=
	\mathcal Tv,
	$
	the assumption $v(\cdot,t)\in L^2(\mathbb R)$ would imply
	$\frac{\mathcal M(\cdot,t)}{H}\in L^2(R_0,\infty)$, which is contradiction with the fact $\frac{\mathcal M(x,t)}{H(x)}\notin L^2(R_0,\infty)$.  This proves the non-existence of regular solutions and finish the proof of Theorem \ref{thm:nonexistence-degenerate}.
	
	The paper is organized as follows. In Section 2, we establish the local well-posedness of regular solutions in the absence of vacuum. In Section 3, we carry out some a priori estimates, which are independent of the positive lower bound of the density, then we prove the Theorem \ref{thm2}. In Section 4, we prove the non-existence of regular solutions when the initial density decays fast at the far-field.

	\section{Local well-posedness of regular solutions}
	
	In this section, we prove the local well-posedness of regular solutions to
	the Cauchy problem \eqref{eq:N_S_system}--\eqref{1.3} in the presence
	of far-field vacuum.
	
	For each $\epsilon\in(0,1)$, we consider the approximate problem
	\begin{align}
		\begin{cases}
			\rho_{\epsilon\tau}
			+
			(\rho_\epsilon u_\epsilon)_y
			=0,
			\\[2mm]
			u_{\epsilon\tau}
			+
			u_\epsilon u_{\epsilon y}
			+
			\dfrac{1}{\rho_\epsilon}p_{\epsilon y}
			-
			\left(
			\rho_\epsilon^{\alpha-1}
			+
			\epsilon
			\right)
			u_{\epsilon yy}
			=
			\alpha
			\rho_\epsilon^{\alpha-2}
			\rho_{\epsilon y}
			u_{\epsilon y},
		\end{cases}
		\label{eq:ns1}
	\end{align}
	where
	\begin{align*}
		p_\epsilon=A\rho_\epsilon^\gamma,
	\end{align*}
	subject to
	\begin{align}
		(\rho_\epsilon,u_\epsilon)|_{\tau=0}
		=
		(\rho_0,u_0).
		\label{eq:approximate-initial}
	\end{align}
	
	Notice that the density equation is not regularized. In particular,
	the far-field behavior of the initial density is preserved throughout
	the approximation procedure. The additional term
	$\epsilon u_{\epsilon yy}$ is introduced only to provide a strictly
	positive lower bound for the second-order coefficient.
	
	We first establish the local existence of solutions to
	\eqref{eq:ns1} for every fixed $\epsilon>0$.
	
	\begin{proposition}
		\label{prop:2.1}
		Let $\epsilon\in(0,1)$ be fixed, and assume that the initial data
		$(\rho_0,u_0)$ satisfy the assumptions of Theorem~1.1. Then there
		exists a time $T_\epsilon>0$ such that
		\eqref{eq:ns1}--\eqref{eq:approximate-initial}
		admits a unique local regular solution
		$(\rho_\epsilon,u_\epsilon)$ on $[0,T_\epsilon]$.
	\end{proposition}
	
	\begin{proof}
		We use Banach's fixed-point theorem.
		
		For $T>0$, define
		\begin{align*}
			X_T^\epsilon
			:=
			\left\{
			U\in
			L^\infty(0,T;H^1(\mathbb R))
			\cap
			L^2(0,T;H^2(\mathbb R)):
			U(0)=u_0,\
			\|U\|_{X_T}\leq R_\epsilon
			\right\},
		\end{align*}
		where
		\begin{align*}
			\|U\|_{X_T}
			:=
			\|U\|_{L^\infty(0,T;H^1)}
			+
			\|U\|_{L^2(0,T;H^2)},
		\end{align*}
		and $R_\epsilon>0$ will be chosen later.
		
		Let $U\in X_T^\epsilon$ be given. We first solve
		\begin{align}
			\rho_\tau+(\rho U)_y=0,
			\qquad
			\rho|_{\tau=0}=\rho_0,
			\label{eq:rho-U}
		\end{align}
		and denote its solution by $\rho_U$.
		
		Since
		\begin{align*}
			U
			\in
			L^2(0,T;H^2(\mathbb R)),
		\end{align*}
		the one-dimensional Sobolev embedding gives
		\begin{align*}
			U_y
			\in
			L^2(0,T;L^\infty(\mathbb R))
			\subset
			L^1(0,T;L^\infty(\mathbb R)).
		\end{align*}
		Hence the flow associated with $U$ is well defined. If
		$X(\tau;\xi)$ denotes the corresponding particle trajectory, then
		\begin{align}
			\rho_U(X(\tau;\xi),\tau)
			=
			\rho_0(\xi)
			\exp
			\left(
			-\int_0^\tau
			U_y(X(s;\xi),s)\,ds
			\right).
			\label{eq:rho-flow}
		\end{align}
		Consequently,
		\begin{align}
			\rho_U(y,\tau)>0
			\label{eq:rho-positive}
		\end{align}
		for every finite $y$ and $\tau\in[0,T]$, provided
		$\rho_0(y)>0$ for every finite $y$. We emphasize that
		\eqref{eq:rho-positive} is only a pointwise positivity statement;
		no uniform positive lower bound of $\rho_U$ on $\mathbb R$ is
		required.
		
		Moreover,
		\begin{align*}
			\int_0^T
			\|U_y(\tau)\|_{L^\infty}\,d\tau
			\leq
			C T^{1/2}
			\|U\|_{L^2(0,T;H^2)}
			\leq
			C T^{1/2}R_\epsilon.
		\end{align*}
		Therefore the standard estimates for the transport equation,
		together with the assumptions on the initial density in
		Theorem~\ref{thm1}, give the density estimates required below. In
		particular, all weighted density quantities appearing in the
		energy estimates remain controlled on a sufficiently short time
		interval.
		
		We next construct the velocity. Since the coefficients containing
		negative powers of $\rho_U$ need not be uniformly bounded at
		spatial infinity, we first solve the linearized velocity equation
		on a bounded interval. Such a procedure would require
		artificial boundary conditions which are unrelated to the Cauchy
		problem. Instead, we introduce a spatial cutoff while keeping the
		equation on the whole real line.
		
		Let $\chi\in C_c^\infty(\mathbb R)$ satisfy
		\begin{align*}
			0\leq\chi\leq1,
			\qquad
			\chi(y)=1
			\quad\text{for }|y|\leq1,
			\qquad
			\chi(y)=0
			\quad\text{for }|y|\geq2,
		\end{align*}
		and set
		\begin{align*}
			\chi_R(y):=\chi\left(\frac{y}{R}\right),
			\qquad
			R>1.
		\end{align*}
		Then
		\begin{align*}
			\|\chi_R'\|_{L^\infty}
			\leq
			\frac{C}{R},
			\qquad
			\|\chi_R''\|_{L^\infty}
			\leq
			\frac{C}{R^2}.
		\end{align*}
		
		For each fixed $R>1$, consider on
		$\mathbb R\times(0,T)$ the linear problem
		\begin{align}
			u_{R\tau}
			-
			\left(
			\chi_R\rho_U^{\alpha-1}
			+
			\epsilon
			\right)
			u_{Ryy}
			+
			\chi_R
			\left(
			U
			-
			\alpha
			\rho_U^{\alpha-2}\rho_{Uy}
			\right)
			u_{Ry}
			=
			-
			\chi_R
			\frac{1}{\rho_U}
			(\rho_U^\gamma)_y,
		\end{align}
		subject to
		\begin{align}
			u_R|_{\tau=0}=u_0.
		\end{align}
		
		For a fixed $R$, the coefficients in the above auxiliary problem are
		bounded. Indeed, the flow generated by $U$
		moves points by at most
		\begin{align*}
			\int_0^T
			\|U(\tau)\|_{L^\infty}\,d\tau
			\leq
			C T R_\epsilon.
		\end{align*}
		Hence, for $|y|\leq2R$, the corresponding initial footpoints remain
		in a fixed compact interval. Since $\rho_0$ is continuous and
		strictly positive at every finite point, \eqref{eq:rho-flow}
		implies
		\begin{align*}
			\inf_{\substack{|y|\leq2R\\0\leq\tau\leq T}}
			\rho_U(y,\tau)
			>0.
		\end{align*}
		Thus all coefficients multiplied by $\chi_R$ are bounded on
		$\mathbb R\times[0,T]$. Moreover,
		\begin{align*}
			\chi_R\rho_U^{\alpha-1}+\epsilon
			\geq
			\epsilon.
		\end{align*}
		Therefore the auxiliary cutoff problem is a uniformly parabolic Cauchy
		problem with bounded coefficients, and standard
		linear parabolic theory gives a unique solution
		\begin{align*}
			u_R
			\in
			L^\infty(0,T;H^1(\mathbb R))
			\cap
			L^2(0,T;H^2(\mathbb R)).
		\end{align*}
		
		We now derive estimates which are independent of $R$. Using the
		density estimates obtained from \eqref{eq:rho-U}, testing the cutoff
		velocity equation by the usual $H^1$ multipliers, and using
		$0\leq\chi_R\leq1$ together with the bounds on the derivatives of
		$\chi_R$, we obtain
		\begin{align}
			\sup_{0\leq\tau\leq T}
			\|u_R(\tau)\|_{H^1}^2
			+
			\int_0^T
			\|u_{Ryy}\|_2^2\,d\tau
			\leq
			C_\epsilon
			\left(
			1+\|u_0\|_{H^1}^2
			\right),
			\label{eq:u-linear-estimate}
		\end{align}
		where $C_\epsilon$ is independent of $R$. Here the terms containing
		negative powers of $\rho_U$ are estimated by the corresponding
		weighted density quantities, and therefore no lower bound of
		$\rho_U$ on the whole real line enters the constant in
		\eqref{eq:u-linear-estimate}.
		
		It follows from \eqref{eq:u-linear-estimate} that, after passing to a
		subsequence,
		\begin{align*}
			u_R
			&\overset{*}{\rightharpoonup} u \quad \text{in } L^\infty(0,T;H^1(\mathbb R)), \quad \text{as } R \rightarrow +\infty,
			\\
			u_R
			&\rightharpoonup u \quad \text{in } L^2(0,T;H^2(\mathbb R)), \quad \text{as } R \rightarrow +\infty.
		\end{align*}
		On every bounded interval, the coefficients in the cutoff velocity
		equation are independent of $R$ once $R$ is sufficiently
		large. In addition, the equation gives a local bound for
		$u_{R\tau}$. Hence the Aubin--Lions compactness lemma yields the
		strong convergence needed to pass to the limit locally.
		Therefore, letting $R\to\infty$ in the cutoff velocity equation, we obtain
		\begin{align}
			u_\tau
			-
			\left(
			\rho_U^{\alpha-1}
			+
			\epsilon
			\right)u_{yy}
			+
			\left(
			U
			-
			\alpha
			\rho_U^{\alpha-2}\rho_{Uy}
			\right)u_y
			=
			-
			\frac{1}{\rho_U}
			(\rho_U^\gamma)_y,
			\label{eq:u-U}
		\end{align}
		subject to
		\begin{align}
			u|_{\tau=0}=u_0.
			\label{eq:u-U-initial}
		\end{align}
		We define
		\begin{align*}
			\Phi_\epsilon(U):=u.
		\end{align*}
		By weak lower semicontinuity, \eqref{eq:u-linear-estimate} also holds
		for $u$. Consequently, by choosing $R_\epsilon$ sufficiently large
		and then $T>0$ sufficiently small, we obtain
		\begin{align*}
			\Phi_\epsilon(X_T^\epsilon)
			\subset
			X_T^\epsilon.
		\end{align*}
		
		We now verify the contraction property. Let
		$U_1,U_2\in X_T^\epsilon$, and define
		\begin{align*}
			u_i
			=
			\Phi_\epsilon(U_i),
			\qquad
			\rho_i
			=
			\rho_{U_i},
			\qquad
			i=1,2.
		\end{align*}
		Set
		\begin{align*}
			\bar U
			:=
			U_1-U_2,
			\qquad
			\bar u
			:=
			u_1-u_2,
			\qquad
			\bar\rho
			:=
			\rho_1-\rho_2.
		\end{align*}
		
		Subtracting the two density equations gives
		\begin{align}
			\bar\rho_\tau
			+
			(\bar\rho U_1)_y
			=
			-
			(\rho_2\bar U)_y,
			\qquad
			\bar\rho|_{\tau=0}=0.
			\label{eq:rho-difference-new}
		\end{align}
		The standard energy estimate for the transport equation gives,
		for some $\theta>0$,
		\begin{align}
			\|\bar\rho\|_{L^\infty(0,T;H^1)}
			\leq
			C T^\theta
			\|\bar U\|_{X_T}.
			\label{eq:rho-difference-estimate-new}
		\end{align}
		
		On the other hand, subtracting the two equations for $u_1$ and
		$u_2$ yields
		\begin{align}
			\bar u_\tau
			-
			\left(
			\rho_1^{\alpha-1}
			+
			\epsilon
			\right)
			\bar u_{yy}
			+
			\left(
			U_1
			-
			\alpha
			\rho_1^{\alpha-2}\rho_{1y}
			\right)
			\bar u_y
			=
			\mathcal F,
			\label{eq:u-difference-new}
		\end{align}
		with
		\begin{align*}
			\bar u|_{\tau=0}=0,
		\end{align*}
		where
		\begin{align*}
			\mathcal F
			={}&
			\left(
			\rho_1^{\alpha-1}
			-
			\rho_2^{\alpha-1}
			\right)
			u_{2yy}
			-
			\bar U u_{2y}
			\\
			&+
			\alpha
			\left(
			\rho_1^{\alpha-2}\rho_{1y}
			-
			\rho_2^{\alpha-2}\rho_{2y}
			\right)
			u_{2y}
			\\
			&-
			\left[
			\frac{1}{\rho_1}(\rho_1^\gamma)_y
			-
			\frac{1}{\rho_2}(\rho_2^\gamma)_y
			\right].
		\end{align*}
		Using \eqref{eq:rho-difference-estimate-new}, together with the
		same weighted estimates for the density coefficients as above, the
		energy estimate for \eqref{eq:u-difference-new} gives
		\begin{align}
			\|\bar u\|_{X_T}
			\leq
			C_\epsilon T^\theta
			\|\bar U\|_{X_T}
			\label{eq:contraction-new}
		\end{align}
		for some $\theta>0$.
		
		Therefore, after decreasing $T$ if necessary so that
		\begin{align*}
			C_\epsilon T^\theta<1,
		\end{align*}
		the mapping $\Phi_\epsilon$ is a contraction on
		$X_T^\epsilon$. Banach's fixed-point theorem gives a unique fixed
		point $u_\epsilon$. Setting
		\begin{align*}
			\rho_\epsilon
			=
			\rho_{u_\epsilon},
		\end{align*}
		we obtain a unique local solution
		$(\rho_\epsilon,u_\epsilon)$ of
		\eqref{eq:ns1}--\eqref{eq:approximate-initial}.
		The remaining time regularities in the definition of a regular
		solution follow from \eqref{eq:ns1} and the corresponding energy
		estimates.
	\end{proof}

	For the remainder of this paragraph, $\epsilon\in(0,1)$ is fixed and
	we suppress the subscript $\epsilon$. By Proposition~\ref{prop:2.1},
	there exists a time $T_1>0$ such that the problem \eqref{eq:ns1}
	admits a unique local solution $(\rho,u)$ on $[0,T_1]$ satisfying
	\begin{align*}
		\rho
		&\in
		L^\infty([0,T_1];H^1(\mathbb{R})),
		\qquad
		\rho_\tau
		\in
		L^\infty([0,T_1];L^2(\mathbb{R}))
		\cap
		L^2([0,T_1];H^1(\mathbb{R})),
		\\
		u
		&\in
		L^\infty([0,T_1];H^1(\mathbb{R}))
		\cap
		L^2([0,T_1];H^2(\mathbb{R})),
		\qquad
		u_\tau
		\in
		L^\infty([0,T_1];L^2(\mathbb{R})),
		\\
		\rho^{\frac{\delta}{2}}u_{y\tau}
		&\in
		L^\infty([0,T_1];L^2(\mathbb{R})),
		\qquad
		\rho_{y\tau}
		\in
		L^2([0,T_1];L^2(\mathbb{R})).
	\end{align*}
	
	Since the data $(\rho,u)|_{\tau=T_1}$ retain the regularity required in
	Proposition~\ref{prop:2.1}, the local solution can be continued beyond
	$T_1$. Repeating this argument, we obtain a maximal existence time
	$T_M\in(0,\infty]$ such that the solution $(\rho,u)$ is defined on
	$[0,T_M)$ and, for every $T\in(0,T_M)$,
	\begin{align*}
		\rho
		&\in
		L^\infty([0,T];H^1(\mathbb{R})),
		\qquad
		\rho_\tau
		\in
		L^\infty([0,T];L^2(\mathbb{R}))
		\cap
		L^2([0,T];H^1(\mathbb{R})),
		\\
		u
		&\in
		L^\infty([0,T];H^1(\mathbb{R}))
		\cap
		L^2([0,T];H^2(\mathbb{R})),
		\qquad
		u_\tau
		\in
		L^\infty([0,T];L^2(\mathbb{R})),
		\\
		\rho^{\frac{\delta}{2}}u_{y\tau}
		&\in
		L^\infty([0,T];L^2(\mathbb{R})),
		\qquad
		\rho_{y\tau}
		\in
		L^2([0,T];L^2(\mathbb{R})).
	\end{align*}
	
	For the approximation argument used in the proof of Theorem~\ref{thm1}, we
	need local-in-time a priori estimates which are independent of
	$\epsilon$. These estimates are obtained by the same energy arguments
	as those used for the global a priori estimates in Section~3. The
	additional term $\epsilon u_{\epsilon yy}$ is dissipative and does not
	affect the corresponding upper bounds. Consequently, there exist
	positive constants $T$ and $C$, independent of $\epsilon$, such that
	\begin{align}
		\sup_{0\leq\tau\leq T}
		\left\|
		\left(
		\rho_\epsilon,
		\rho_{\epsilon y},
		\rho_{\epsilon\tau},
		u_\epsilon,
		u_{\epsilon y},
		u_{\epsilon\tau},
		\rho_\epsilon^{\frac{\delta}{2}}u_{\epsilon y\tau}
		\right)
		\right\|_2
		\leq C,
		\label{2.8}
	\end{align}
	and
	\begin{align}
		\int_0^T
		\left\|
		\left(
		\rho_{\epsilon y\tau},
		u_{\epsilon yy}
		\right)
		\right\|_2^2
		d\tau
		\leq C.
		\label{2.9}
	\end{align}
	The estimates \eqref{2.8}--\eqref{2.9} prevent the norms entering the
	local existence theory from blowing up before time $T$. Therefore, by
	the continuation argument above, every approximate solution can be
	extended to the common time interval $[0,T]$.
	
	We are now ready to prove Theorem~\ref{thm1}.
	
	\begin{proof}[Proof of Theorem~\ref{thm1}]
		We divide the proof into two steps.
		
		\medskip
		\noindent
		\textbf{Step 1. Existence.}
		
		For every $\epsilon\in(0,1)$, let
		$(\rho_\epsilon,u_\epsilon)$ be the solution of the approximate
		problem constructed above. By \eqref{2.8}--\eqref{2.9}, all
		approximate solutions are defined on the same interval $[0,T]$,
		where $T$ is independent of $\epsilon$.
		
		By the Banach--Alaoglu theorem, after passing to a subsequence,
		still denoted by $(\rho_\epsilon,u_\epsilon)$, letting $\epsilon \rightarrow 0$, we have
		\begin{align}\label{2.151}
			\begin{aligned}
				\rho_\epsilon
				&\overset{*}{\rightharpoonup}
				\rho
				&&\text{in }
				L^\infty(0,T;H^1(\mathbb R)),
				\\
				\rho_{\epsilon\tau}
				&\overset{*}{\rightharpoonup}
				\rho_\tau
				&&\text{in }
				L^\infty(0,T;L^2(\mathbb R)),
				\\
				u_\epsilon
				&\overset{*}{\rightharpoonup}
				u
				&&\text{in }
				L^\infty(0,T;H^1(\mathbb R)),
				\\
				u_{\epsilon\tau}
				&\overset{*}{\rightharpoonup}
				u_\tau
				&&\text{in }
				L^\infty(0,T;L^2(\mathbb R)),
				\\
				u_{\epsilon y}
				&\rightharpoonup
				u_y
				&&\text{in }
				L^2(0,T;H^1(\mathbb R)),
				\\
				\rho_{\epsilon y\tau}
				&\rightharpoonup
				\rho_{y\tau}
				&&\text{in }
				L^2(0,T;L^2(\mathbb R)).
			\end{aligned}
		\end{align}
		In addition, by \eqref{2.8},
		$\rho_\epsilon^{\frac{\delta}{2}}
		u_{\epsilon y\tau}$ is uniformly bounded in
		$L^\infty(0,T;L^2(\mathbb R))$. Hence, after extracting a further
		subsequence,
		\begin{align}
			\rho_\epsilon^{\frac{\delta}{2}}
			u_{\epsilon y\tau}
			\overset{*}{\rightharpoonup}
			q
			\quad
			\text{in }
			L^\infty(0,T;L^2(\mathbb R))
			\label{2.16}
		\end{align}
		for some $q$, as $\epsilon\to 0$.
		
		Fix $r>0$. From \eqref{2.151}, together with the
		compact embedding
		\begin{align*}
			H^1(-r,r)
			\subset\subset
			H^s(-r,r),
			\qquad
			0\leq s<1,
		\end{align*}
		the Aubin--Lions compactness lemma and a standard interpolation
		argument yield
		\begin{align}
			\rho_\epsilon
			\longrightarrow
			\rho,
			\qquad
			u_\epsilon
			\longrightarrow
			u
			\quad
			\text{strongly in }
			C([0,T];H^s(-r,r))
			\label{2.17}
		\end{align}
		for every $s<1$, as $\epsilon\to 0$. Taking $s\in(1/2,1)$ and using the
		one-dimensional Sobolev embedding, we further obtain
		\begin{align}
			\rho_\epsilon
			\longrightarrow
			\rho,
			\qquad
			u_\epsilon
			\longrightarrow
			u
			\quad
			\text{strongly in }
			C([0,T];L^\infty(-r,r)),
			\label{2.18}
		\end{align}
		as $\epsilon\to 0$. 	Since $r>0$ is arbitrary, a Cantor diagonal argument gives a
		single subsequence for which the above local strong convergences
		hold on every bounded interval.
		
		We next show that the density remains uniformly positive on every
		compact subset of $\mathbb R\times[0,T]$. The continuity equation
		gives
		\begin{align*}
			\rho_\epsilon
			(X_\epsilon(\tau;\xi),\tau)
			=
			\rho_0(\xi)
			\exp
			\left(
			-\int_0^\tau
			u_{\epsilon y}
			(X_\epsilon(s;\xi),s)\,ds
			\right).
		\end{align*}
		By \eqref{2.9} and the one-dimensional Sobolev embedding,
		\begin{align*}
			\int_0^T
			\|u_{\epsilon y}(\tau)\|_{L^\infty}\,d\tau
			\leq C
		\end{align*}
		uniformly in $\epsilon$. Moreover,
		$\{u_\epsilon\}$ is uniformly bounded in
		$L^\infty(0,T;H^1(\mathbb R))$, and hence the particle
		displacement is uniformly bounded on $[0,T]$. Since $\rho_0$ is
		continuous and strictly positive at every finite point, for every
		$r>0$ there exists $c_r>0$, independent of $\epsilon$, such that
		\begin{align}
			\rho_\epsilon(y,\tau)
			\geq
			c_r,
			\qquad
			|y|\leq r,
			\quad
			0\leq\tau\leq T.
			\label{2.19}
		\end{align}
		In particular,
		\begin{align*}
			\rho(y,\tau)>0
		\end{align*}
		for every finite $y$ and $\tau\in[0,T]$.
		
		The local lower bound \eqref{2.19}, together with \eqref{2.8},
		implies that, for every $r>0$, $u_{\epsilon y\tau}$ is uniformly bounded in $L^\infty(0,T;L^2(-r,r))$. Combining this fact with
		\eqref{2.151}, the Aubin--Lions compactness lemma yields
		\begin{align}
			u_{\epsilon y}
			\longrightarrow
			u_y
			\quad
			\text{strongly in }
			L^2(0,T;L^2(-r,r)),
		\end{align}
		as $\epsilon\to 0$. After passing to a further subsequence if necessary,
		\begin{align*}
			u_{\epsilon y\tau}
			\overset{*}{\rightharpoonup}
			u_{y\tau}
			\quad
			\text{in }
			L^\infty(0,T;L^2(-r,r)),
		\end{align*}
		as $\epsilon\to 0$.
		
		We can now pass to the limit in the approximate equations on every
		bounded interval. Indeed, \eqref{2.18} and \eqref{2.19} imply
		that every smooth function of $\rho_\epsilon$ involving a negative
		power of the density converges strongly and uniformly on compact
		subsets to the corresponding function of $\rho$. Together with
		the weak convergence of $\rho_{\epsilon y}$ and the strong local
		convergence of $u_{\epsilon y}$ obtained above, this is sufficient to pass
		to the limit $\epsilon \rightarrow 0$ in the terms \( \frac{1}{\rho_\epsilon}p_{\epsilon y},
		\rho_\epsilon^{\alpha-2}
		\rho_{\epsilon y}
		u_{\epsilon y} \)
		in the sense of distributions.
		
		The artificial viscosity term vanishes as
		$\epsilon\to0$. Indeed, by \eqref{2.9},
		\begin{align*}
			\left\|
			\epsilon u_{\epsilon yy}
			\right\|_{L^2(0,T;L^2(\mathbb R))}
			\leq
			\epsilon
			\left\|
			u_{\epsilon yy}
			\right\|_{L^2(0,T;L^2(\mathbb R))}
			\longrightarrow
			0,
		\end{align*}
		as $\epsilon\to 0$. Hence, passing to the limit in \eqref{eq:ns1}, we conclude that
		$(\rho,u)$ satisfies
		\eqref{eq:N_S_system}--\eqref{1.3}.
		
		It remains to identify the weak limit in \eqref{2.16}. For every
		$r>0$, by \eqref{2.18},
		\begin{align*}
			\rho_\epsilon^{\frac{\delta}{2}}
			\longrightarrow
			\rho^{\frac{\delta}{2}}
			\quad
			\text{strongly in }
			C([0,T];L^\infty(-r,r)), \quad \text{as } \epsilon \rightarrow 0,
		\end{align*}
		while
		\begin{align*}
			u_{\epsilon y\tau}
			\overset{*}{\rightharpoonup}
			u_{y\tau}
			\quad
			\text{in }
			L^\infty(0,T;L^2(-r,r)), \quad \text{as } \epsilon \rightarrow 0.
		\end{align*}
		Therefore
		\begin{align*}
			q
			=
			\rho^{\frac{\delta}{2}}u_{y\tau}
		\end{align*}
		on $(-r,r)\times(0,T)$. Since $r>0$ is arbitrary,
		\begin{align*}
			q
			=
			\rho^{\frac{\delta}{2}}u_{y\tau}
		\end{align*}
		almost everywhere on $\mathbb R\times(0,T)$.
		
		Finally, by the weak lower semicontinuity of the norms,
		\begin{align*}
			\rho
			&\in
			L^\infty([0,T];H^1(\mathbb R)),
			\\
			\rho_\tau
			&\in
			L^\infty([0,T];L^2(\mathbb R))
			\cap
			L^2([0,T];H^1(\mathbb R)),
			\\
			u
			&\in
			L^\infty([0,T];H^1(\mathbb R))
			\cap
			L^2([0,T];H^2(\mathbb R)),
			\\
			u_\tau
			&\in
			L^\infty([0,T];L^2(\mathbb R)),
			\\
			\rho^{\frac{\delta}{2}}u_{y\tau}
			&\in
			L^\infty([0,T];L^2(\mathbb R)),
			\\
			\rho_{y\tau}
			&\in
			L^2([0,T];L^2(\mathbb R)).
		\end{align*}
		Therefore, $(\rho,u)$ is a regular solution to
		\eqref{eq:N_S_system}--\eqref{1.3} on $[0,T]$.
		
		\medskip
		\noindent
		\textbf{Step 2. Uniqueness.}
		
		Let $(\rho_1,u_1)$ and $(\rho_2,u_2)$ be two regular solutions
		with the same initial data. Setting
		\begin{align*}
			\bar\rho
			:=
			\rho_1-\rho_2,
			\qquad
			\bar u
			:=
			u_1-u_2,
		\end{align*}
		and subtracting the corresponding equations, one obtains a system
		for $(\bar\rho,\bar u)$ with zero initial data. Using the
		regularities established above and applying the standard energy
		estimate to the difference system, we obtain
		\begin{align*}
			\frac{d}{d\tau}
			\left(
			\|\bar\rho(\tau)\|_2^2
			+
			\|\bar u(\tau)\|_2^2
			\right)
			\leq
			C(\tau)
			\left(
			\|\bar\rho(\tau)\|_2^2
			+
			\|\bar u(\tau)\|_2^2
			\right),
		\end{align*}
		where
		\begin{align*}
			C\in L^1(0,T).
		\end{align*}
		Since
		\begin{align*}
			\bar\rho|_{\tau=0}
			=
			\bar u|_{\tau=0}
			=
			0,
		\end{align*}
		Gronwall's inequality yields
		\begin{align*}
			\bar\rho
			=
			\bar u
			=
			0
		\end{align*}
		on $\mathbb R\times[0,T]$.
		
		The proof of the theorem is finished.
	\end{proof}

	\section{Global well-posedness of regular solutions}
	In this section, we will present a priori estimates for the regular solutions. Combining the local well-posedness in Theorem \ref{thm1} and a priori estimates in the following, we will prove the global well-posedness in Theorem \ref{thm2}. The a priori estimates will be proved in mass Lagrangian coordinates which can be turned back to the Eulerian coordinates due to the fact that the density is positive everywhere.
	
	It is noted that in mass Lagrangian coordinates, the condition \eqref{1.14}  in Theorem \ref{thm1} is
	\begin{align}\label{Nov26-1}
		m_0=\|\rho_0\|_{L^1}<+\infty, \quad \rho_0\in L^\infty, \quad (\rho_0^\delta)'\in L^\infty, \quad u_0 \in H^1, \quad \frac{u_0}{\sqrt{\rho_0}} \in L^2,
	\end{align}
	and the condition \eqref{1.15} reads as
	\begin{align}\label{Nov26-2}
		(\rho_0^\delta)_{xx} \in L^2, \quad \rho_0^{\frac{\delta+1}{2}} u_{0}'' \in L^2.
	\end{align}
	
	\begin{proposition}\label{prop:3.1}
		Let \((\rho, u)\) be a regular solution to the initial-boundary value problem \eqref{eq:ns}-\eqref{1.9+} on $[0,T]$ with $T>0$. Suppose that the conditions \eqref{1.13} and \eqref{Nov26-1} are satisfied.  Then for any $t\in[0,T]$, it holds that
		\begin{align}
			\int_{0}^{m_0}\left(\frac{1}{2}u^2+\frac{\rho^{\gamma-1}}{\gamma-1} \right)+\int_{0}^{t}\int_{0}^{m_0}\rho^{\delta+1}u_x^2=\int_{0}^{m_0}\left(\frac{1}{2}u_0^2+\frac{\rho_0^{\gamma-1}}{\gamma-1}\right).
		\end{align}
	\end{proposition}
	\begin{proof}
		Multiplying $\eqref{eq:ns}_2$ by \(u\) and integrating the resultant over \([0, m_0]\), one gets, by integration by parts that
		\begin{align}\label{3.2}
			\frac{d}{dt}\int_{0}^{m_0}\frac{u^2}{2}+\int_{0}^{m_0}\rho^{\delta+1}u_x^2=-\int_{0}^{m_0}p_xu.
		\end{align}
		Subsequently, multiplying \(\eqref{eq:ns}_1\) by \(\rho^{\gamma-2}\) and integrating the resultant over \([0, m_0]\), one obtains
		\begin{align}\label{3.3}
			\frac{d}{dt}\int_{0}^{m_0}\frac{\rho^{\gamma-1}}{\gamma-1}+\int_{0}^{m_0}pu_x=0,
		\end{align}
		which, plugged into \eqref{3.2}, yields
		\begin{align*}
			\frac{d}{dt}\int_{0}^{m_0}\left(\frac{1}{2}u^2+\frac{\rho^{\gamma-1}}{\gamma-1} \right)+\int_{0}^{m_0}\rho^{\delta+1}u_x^2=0.
		\end{align*}
		Then we can obtain
		\begin{align*}
			\int_{0}^{m_0}\left(\frac{1}{2}u^2+\frac{\rho^{\gamma-1}}{\gamma-1} \right)+\int_{0}^{t}\int_{0}^{m_0}\rho^{\delta+1}u_x^2=\int_{0}^{m_0}\left(\frac{1}{2}u_0^2+\frac{\rho_0^{\gamma-1}}{\gamma-1}\right).
		\end{align*}
		The proof is finished.
	\end{proof}
	
	\begin{proposition}\label{prop:3.2}
		Under assumptions of Proposition \ref{prop:3.1}, it holds that
		\begin{align}
			\sup_{0\leq t \leq T}\|\rho\|_\infty\leq C,
		\end{align}
		where $C$ is a positive constant depending only on $\delta$ and $\|\rho_0\|_\infty$.
		\begin{proof}
			First, integrating $\eqref{eq:ns}_2$ with respect to \(\xi\) over \((0,x)\), one obtains
			\begin{align}\label{3.5}
				\frac{d}{dt}\int_{0}^{x} u(t,y)\,dy+ p(t,x)=\rho^{\delta+1} u_x.
			\end{align}
			Let \(\eta(t,x) := \int_{0}^{x} u(t,y)\,dy\). Then, \eqref{3.5} can be reformulated as
			\begin{align}\label{3.6}
				\eta_t+\rho^{\delta+1}u_x=-p.
			\end{align}
			By virtue of \eqref{eq:ns}\(_1\), \eqref{3.6} can be rewritten as
			\[
			\eta_t+\frac{1}{\delta}\rho^\delta_t=-p,
			\]
			which implies that
			\begin{align}\label{eq:eta ineq}
				\frac{d}{dt}\bigl(\eta_t+\frac{1}{\delta}\rho^\delta\bigr)\bigl(t,x\bigl)\leq 0.
			\end{align}
			Integrating \eqref{eq:eta ineq} over $(0,t)$, we obtain
			\begin{align*}
				(\eta+\frac{1}{\delta}\rho^\delta)\bigl(t,x\bigr) \leq C.
			\end{align*}
			Using
			\begin{align*}
				\|\eta\bigl(t,x\bigr)\|_\infty=\Bigl|\int_{0}^{x} u(t,y)\,dy\Bigr|&\leq \int_{0}^{m_0}\bigl| u(t,y)\bigr|\,dy\leq \|u\|_2\leq C,
			\end{align*}
			we have
			\begin{align*}
				\|\rho^\delta\|_\infty\leq C\bigl(\|\eta\|_\infty+1\bigr) \leq C.
			\end{align*}
			The proof of the proposition is completed.
		\end{proof}
	\end{proposition}
	
	Next, an \(L^\infty\) estimate for \(u\) and \(v\) is established.
	\begin{proposition}\label{prop:3.3}
		Under assumptions of Proposition \ref{prop:3.1}, it holds that
		\begin{align}
			\sup_{0\leq t \leq T}\bigl(\|u\|_\infty+\|v\|_\infty\bigr)\leq C,\\
			\sup_{0\leq t \leq T}\|\rho_x\|_\infty\leq C,
		\end{align}
		where $C$ is a positive constant depending only on  $\gamma$, $\|u_0\|_{\infty}$, $\|\rho_0\|_\infty$, and $\|(\rho_0^\delta)'\|_\infty$.
	\end{proposition}
	\begin{proof}
		Multiplying \eqref{eq:ns}\(_2\) by \(|u|^{2p-1}u\) and \eqref{1.10} by \(|v|^{2p-1}v\), integrating the resultants over \([0, m_0]\), and adding them together, one obtains
		\begin{equation}
			\begin{aligned}
				&\frac{1}{2p}\frac{d}{dt}\bigl(\|u\|_{2p}^{2p}+\|v\|_{2p}^{2p}\bigr)+\int_{0}^{m_0}\rho^{\delta+1}u^{2p-2}u_x^2\\
				&=-\int_{0}^{m_0} p_x\bigl(u^{2p-1}+v^{2p-1}\bigr)\\
				&=	-A\gamma\int_{0}^{m_0} \rho^{\gamma-\delta}\bigl(u^{2p-1}+v^{2p-1}\bigr)(v-u)\\
				&\leq C\|\rho\|_\infty^{\gamma-\delta}\Bigl|\int_{0}^{m_0} \bigl(u^{2p}+v^{2p}+u^{2p-1}v+uv^{2p-1}\bigr)\Bigr|.
			\end{aligned}\label{3.9}
		\end{equation}
		By Young's inequality, we obtain
		\begin{equation}\label{3.10}
			\begin{aligned}
				\Bigl|\int_{0}^{m_0} \bigl(u^{2p-1}v+uv^{2p-1}\bigr)\Bigr|&\leq \Bigl(\frac{2p-1}{2p}\|u\|_{2p}^{2p}+\frac{1}{2p}\|v\|_{2p}^{2p}+\frac{1}{2p}\|u\|_{2p}^{2p}+\frac{2p-1}{2p}\|v\|_{2p}^{2p}\Bigr)\\
				&\leq \bigl(\|u\|_{2p}^{2p}+\|v\|_{2p}^{2p}\bigr).
			\end{aligned}
		\end{equation}
		Combining \eqref{3.9}--\eqref{3.10}, it follows that
		\begin{align}
			\frac{d}{dt}\bigl(\|u\|_{2p}^{2p}+\|v\|_{2p}^{2p}\bigr)\lesssim  2p\bigl(\|u\|_{2p}^{2p}+\|v\|_{2p}^{2p}\bigr).
		\end{align}
		Applying Gronwall's inequality, we have
		\begin{align*}
			\|u\|_{2p}^{2p}+\|v\|_{2p}^{2p}\leq Ce^{2pt}\bigl(\|u_0\|_{2p}^{2p}+\|v_0\|_{2p}^{2p}\bigr),
		\end{align*}
		which leads to
		\begin{align}
			\|u\|_{2p}+\|v\|_{2p}\leq Ce^{t}\bigl(\|u_0\|_{2p}+\|v_0\|_{2p}\bigr).
		\end{align}
		Noting that $C$ is independent of $p$, letting $p\to \infty$ yields the \(L^\infty\) estimates of u and v.
		
		Since $v=u+\frac{\rho^{\delta}_x}{\delta}$, one obtains
		\begin{align*}
			\|\rho^\delta_x\|_\infty=\delta\|v-u\|_\infty\leq \|u\|_\infty+\|v\|_\infty\leq C	.
		\end{align*}
		Then, we have
		\[
		\|\rho_x\|_\infty=\|\rho^{1-\delta}\rho^{\delta-1}\rho_x\|_\infty\leq \|\rho\|_\infty^{1-\delta}\|\rho^{\delta-1}\rho_x\|_\infty\leq C.
		\]
		The proof of the proposition is finished.
	\end{proof}
	
	Based on $L^{\infty}$ estimates of $\rho$ and $\rho_x$, we have
	\begin{proposition}\label{prop:3.4}
		Under assumptions of Proposition \ref{prop:3.1}, it holds that
		\begin{align}
			\sup_{0\leq t \leq T}\|u_x\|_2^2+\int_{0}^{T}\int_{0}^{m_0}\rho^{\delta+1} u_{xx}^2\leq C,\\
			\int_{0}^{T}\|\rho^\frac{\delta+1}{2} u_x\|_\infty^2\, ds\leq C,\\
			\int_{0}^{T} \|\rho_t\|_\infty^2 \, ds \leq C,
			\label{eq:rho_t estiamte}
		\end{align}
		where $C$ is a positive constant depending only on $\gamma$, $\delta$, $\|\rho_0\|_{\infty}$, $\|(\rho_0^\delta)'\|_{\infty}$ and $\|u_0\|_{H^1}$.
		\begin{proof}
			Differentiating \eqref{eq:ns}\(_2\) with respect to \(x\), multiplying the resultant by \(u_x\), and integrating over \([0, m_0]\), one obtains
			\begin{equation}
				\begin{aligned}
					\frac{1}{2}\frac{d}{dt}\|u_x\|_2^2+\int_{0}^{m_0}\rho^{\delta+1} u_{xx}^2 &= \gamma A\int_{0}^{m_0} \rho^{\gamma-1}\rho_x u_{xx} - (\delta+1)\int_{0}^{m_0}\rho^\delta\rho_x u_xu_{xx} \\
					&\lesssim\|\rho^{\delta-1}\rho_x\|_\infty\|\rho\|_\infty^{\gamma-\frac{3\delta+1}{2}}\int_{0}^{m_0}\rho ^\frac{\delta+1}{2}u_{xx}\\
					&+\|\rho^{\delta-1}\rho_x\|_\infty^\frac{1}{2}\|\rho_x\|_\infty^\frac{1}{2}\|u_x\|_2\|\rho^{\delta+1} u_{xx}\|_2\\
					&\lesssim\|\rho^{\delta-1}\rho_x\|_\infty\|\rho\|_\infty^{\gamma-\frac{3\delta+1}{2}}\bigl(\frac{1}{\epsilon}+\epsilon\|\rho u_{xx}\|_2^2\bigr)\\
					&+\|\rho^{\delta-1}\rho_x\|_\infty^\frac{1}{2}\|\rho_x\|_\infty^\frac{1}{2}\bigl(\frac{1}{\epsilon}\|u_x\|_2^2+\epsilon\|\rho u_{xx}\|_2^2\bigl).
				\end{aligned}\label{3.16}
			\end{equation}
			It follows that
			\begin{align}\label{3.17}
				\frac{d}{dt}\|u_x\|_2^2+\int_{0}^{t}\int_{0}^{m_0}\rho^{\delta+1} u_{xx}^2\leq C(\|u_x\|_2^2+1).
			\end{align}
			Using Gronwall's inequality yields
			\begin{align}\label{3.13}
				\sup_{0\leq t \leq T}\|u_x\|_2^2+\int_{0}^{t}\int_{0}^{m_0}\rho^2u_{xx}^2\leq C(\|u_0'\|_2^2+1).
			\end{align}
			Using \eqref{3.13}, Propositions \ref{prop:3.1}--\ref{prop:3.3}, and the Gagliardo--Nirenberg inequality, one obtains
			\begin{align*}
				\int_{0}^{t}\|\rho^\frac{\delta+1}{2} u_x\|_\infty^2 ds&\leq\int_{0}^{t}\|\rho^\frac{\delta+1}{2} u_x\|_2\left\|\frac{\delta+1}{2}\rho^\frac{\delta-1}{2}\rho_xu_x+\rho^\frac{\delta+1}{2} u_{xx}\right\|_2ds\\
				&\leq C\int_{0}^{t}\|\rho\|_{L^\infty}^\frac{\delta+1}{2}\|u_x\|_2\bigl(\|\rho\|_{L^\infty}^\frac{\delta-1}{2}\|\rho_x\|_\infty\|u_x\|_2+\|\rho^\frac{\delta+1}{2} u_{xx}\|_2\bigr)ds\\
				&\leq C\int_{0}^{t}\bigl(\|u_x\|_2^2+\|\rho^\frac{\delta+1}{2} u_{xx}\|_2^2\bigr)ds\\
				&\leq C.
			\end{align*}
			By $\eqref{eq:ns}_1$, \eqref{3.13} and Gagliardo–Nirenberg inequality, one gets
			\begin{align*}
				\|\rho_t\|_\infty&=\|\rho^2u_x\|_\infty\leq C\|\rho^2u_x\|_2^\frac{1}{2}\|2\rho\rho_xu_x+\rho^2u_{xx}\|_2^\frac{1}{2}\\
				&\leq C\|\rho^2u_x\|_2^\frac{1}{2}\bigl(\|\rho\|_\infty^\frac{1}{2}\|\rho_x\|_\infty^\frac{1}{2}\|u_x\|_2^\frac{1}{2}+\|\rho\|_\infty^\frac{3-\delta}{4}\|\rho^\frac{\delta+1}{2} u_{xx}\|_2^\frac{1}{2}\bigr)\\
				&\leq C\bigl(\|u_x\|_2+\|\rho^\frac{\delta+1}{2} u_{xx}\|_2\bigr),
			\end{align*}
			which implies \eqref{eq:rho_t estiamte}. The proof of the proposition is completed.
		\end{proof}
	\end{proposition}
	
	Next, we establish that the decay behavior of the density to vacuum near the boundary is preserved in time.
	\begin{proposition}
		Under assumptions of Proposition \ref{prop:3.1}, it holds that
		\begin{align}
			C_1|\rho_0|   \leq |\rho|\leq C_2|\rho_0| ,
		\end{align}
		where $C_1$ and $C_2$ are two positive constants.
		\begin{proof}
			By $\eqref{eq:ns}_1$, one  gets
			\begin{align*}
				\log (\rho)_t=-\rho u_x.
			\end{align*}
			Thus, one has that
			\begin{align}
				\rho=\rho_0 e^{-\int_{0}^{t} \rho u_x ds},
			\end{align}
			which implies
			\[
			e^{-\int_{0}^{t} \|\rho u_x\|_\infty ds}\rho_0\leq \rho\leq e^{\int_{0}^{t} \|\rho u_x\|_\infty ds}\rho_0.
			\]
			Then, by Proposition \ref{prop:3.4}, we obtain
			\[
			e^{C_1 t} |\rho_0|   \leq |\rho|\leq e^{C_2 t} |\rho_0|,
			\]
			where $C_1=-\|\rho u_x\|_\infty$ and $C_2=\|\rho u_x\|_\infty$.
			Thus the proof of the proposition is finished.
		\end{proof}
	\end{proposition}
	
	In the following lemma, we obtain estimates on $v_x$ and $\rho_{xx}$.
	\begin{proposition}\label{prop:3.5}
		Under the assumptions of Proposition \ref{prop:3.1} and condition \eqref{Nov26-2}, it holds that
		\begin{align}	
			\sup_{0\leq t \leq T} \left(\left\|v_x\right\|_2+\left\|\rho^\delta_{xx}\right\|_2\right) \leq C,
		\end{align}
		where $C$ is a positive constant depending only on $\gamma$, $\delta$, $\|\rho_0\|_\infty$, $\|(\rho_0^\delta)'\|_\infty$, $\|(\rho_0^\delta)''\|_{L^2}$, and $\|u_0\|_{H^1}$.
	\end{proposition}
	\begin{proof}
		It follows from \eqref{1.10} that
		\[
		v_t=-\gamma\rho^{\gamma-\delta}(v-u),
		\]
		which leads to
		\[
		\frac{d}{dt}(e^{\gamma\int_{0}^{t}\rho^{\gamma-\delta}ds}v)=\gamma e^{\gamma\int_{0}^{t}\rho^{\gamma-\delta}ds}\rho^{\gamma-\delta}u,
		\]
		and
		\begin{align}\label{3.19}
			v=e^{-\gamma\int_{0}^{t}\rho^{\gamma-\delta}ds}v_0+\gamma e^{-\gamma\int_{0}^{t}\rho^{\gamma-\delta}ds}\int_{0}^{t}e^{\gamma\int_{0}^{s}\rho^{\gamma-\delta}d\tau}\rho^{\gamma-\delta}u\,ds.
		\end{align}
		Differentiating \eqref{3.19} with respect to $x$, one obtains that
		\begin{align}\label{eq:vx}
			v_x = \sum_{i=1}^{6} J_i,
		\end{align}
		where
		\begin{align*}
			J_1&=\gamma e^{-\gamma\int_{0}^{t}\rho^{\gamma-\delta} \, ds}v_0',\\
			J_2&=-\gamma(\gamma-\delta) e^{-\gamma\int_{0}^{t}\rho^{\gamma-\delta} \, ds}v_0\int_{0}^{t}\rho^{\gamma-\delta-1}\rho_x \, ds,\\
			J_3&=-\gamma^2(\gamma-\delta) e^{-\gamma\int_{0}^{t}\rho^{\gamma-\delta}ds}\int_{0}^{t}e^{\gamma\int_{0}^{s}\rho^{\gamma-\delta}d\tau}\rho^{\gamma-\delta}u\,ds\int_{0}^{t}\rho^{\gamma-\delta-1}\rho_x\,ds,\\
			J_4&=\gamma^2(\gamma-\delta) e^{-\gamma\int_{0}^{t}\rho^{\gamma-\delta} \, ds}\int_{0}^{t}e^{\gamma\int_{0}^{t}\rho^{\gamma-\delta} \, d\tau}\,\int_{0}^{s}\rho^{\gamma-\delta-1}\rho_x \, d\tau \, \rho^{\gamma-\delta} u \, ds,\\
			J_5&=\gamma(\gamma-\delta) e^{-\gamma\int_{0}^{t}\rho^{\gamma-\delta}ds}\int_{0}^{t}e^{\gamma\int_{0}^{s}\rho^{\gamma-\delta}d\tau}\rho^{\gamma-\delta-1}\rho_x u\,ds,\\
			J_6&=\gamma e^{-\gamma\int_{0}^{t}\rho^{\gamma-\delta}ds}\int_{0}^{t}e^{\gamma\int_{0}^{s}\rho^{\gamma-\delta}d\tau}\rho^{\gamma-\delta} u_x\,ds.
		\end{align*}		
		By Propositions \ref{prop:3.1}--\ref{prop:3.4} and Minkowski's inequality, one obtains
		\begin{align*}			
			\left\|J_1\right\|_2
			&= \left\|e^{-\gamma\int_{0}^{t}\rho^{\gamma-\delta} \, ds}v_0'\right\|_2
			\leq e^{C\left\|\rho\right\|_\infty^{\gamma-\delta}}\left\|v_0'\right\|_2, \\
			\left\|J_2\right\|_2
			&= \left\|\gamma e^{-\gamma\int_{0}^{t}\rho^{\gamma-\delta} \, ds}v_0\int_{0}^{t}\rho^{\gamma-\delta-1}\rho_x \, ds\right\|_2 \\
			&\leq C e^{CT\left\|\rho\right\|_\infty^{\gamma-\delta} }\left\|v_0\right\|_\infty\int_{0}^{t}\left\|\rho^{\gamma-\delta-1}\rho_x\right\|_2 \, ds \\
			&\leq C T e^{CT\left\|\rho\right\|_\infty^{\gamma-\delta} }\left\|v_0\right\|_\infty\|\rho\|_\infty^{\gamma-2\delta}\left\|\rho^{\delta-1}\rho_x\right\|_\infty, \\
			\left\|J_3\right\|_2
			&= \left\|-\gamma^2(\gamma-\delta) e^{-\gamma\int_{0}^{t}\rho^{\gamma-\delta}ds}\int_{0}^{t}e^{\gamma\int_{0}^{s}\rho^{\gamma-\delta}d\tau}\rho^{\gamma-\delta}u\,ds\int_{0}^{t}\rho^{\gamma-\delta-1}\rho_x\,ds\right\|_2 \\
			&\leq C e^{\int_{0}^{t}\left\|\rho\right\|_\infty^{\gamma-\delta} \, ds}\int_{0}^{t}\left\|\rho^{\gamma-2\delta}\right\|_\infty\left\|\rho^\delta_x\right\|_\infty \, ds \int_{0}^{t}e^{CT\left\|\rho\right\|_\infty^{\gamma-\delta}}\left\|\rho^{\gamma-\delta} u\right\|_2 \, ds \\
			&\leq C T e^{CT\left\|\rho\right\|_\infty}\left\|\rho^{\gamma-2\delta}\right\|_\infty\left\|\rho^\delta_x\right\|_\infty\int_{0}^{t}\left\|\rho u\right\|_2 \, ds, \\	
			\left\|J_4\right\|_2
			&= \left\|\gamma^2(\gamma-\delta) e^{-\gamma\int_{0}^{t}\rho^{\gamma-\delta} \, ds}\int_{0}^{t}e^{\gamma\int_{0}^{t}\rho^{\gamma-\delta} \, d\tau}\,\int_{0}^{s}\rho^{\gamma-\delta-1}\rho_x \, d\tau \, \rho^{\gamma-\delta} u \, ds\right\|_2 \\
			&\leq C T e^{\int_{0}^{t}\left\|\rho\right\|_\infty^{\gamma-\delta} \, ds}\int_{0}^{t}e^{CT\left\|\rho\right\|_\infty^{\gamma-\delta} }\left\|\rho\right\|_\infty^{2\gamma-3\delta}\left\|\rho^\delta_x\right\|_\infty \left\| u\right\|_2 \, ds \\
			&\leq C T e^{T\left\|\rho\right\|_\infty^{\gamma-\delta}}\left\|\rho\right\|_\infty^{2\gamma-3\delta}\left\|\rho^\delta_x\right\|_\infty\|_\infty\int_{0}^{t}\left\| u\right\|_2 \, ds ,\\
			\left\|J_5\right\|_2
			&= \left\|\gamma(\gamma-\delta) e^{-\gamma\int_{0}^{t}\rho^{\gamma-\delta}ds}\int_{0}^{t}e^{\gamma\int_{0}^{s}\rho^{\gamma-\delta}d\tau}\rho^{\gamma-\delta-1}\rho_x u\,ds\right\|_2 \\
			&\leq C e^{\int_{0}^{t}\left\|\rho\right\|_\infty^{\gamma-\delta} \, ds}\int_{0}^{t}e^{CT\left\|\rho\right\|_\infty^{\gamma-\delta} }\left\|\rho^{\gamma-\delta-1}\rho_x u\right\|_2 \, ds \\
			&\leq C T e^{CT\left\|\rho\right\|_\infty}\left\|\rho_x\right\|_\infty\int_{0}^{t}\left\|\rho^{\gamma-2\delta}\right\|_\infty\left\|\rho^\delta_x\right\|_\infty\left\|u\right\|_2 \, ds ,\\
			\left\|J_6\right\|_2
			&= \left\|\gamma e^{-\gamma\int_{0}^{t}\rho^{\gamma-\delta}ds}\int_{0}^{t}e^{\gamma\int_{0}^{s}\rho^{\gamma-\delta}d\tau}\rho^{\gamma-\delta} u_x\,ds\right\|_2 \\
			&\leq C e^{\int_{0}^{t}\left\|\rho\right\|_\infty^{\gamma-\delta} \, ds}\int_{0}^{t}e^{CT\left\|\rho\right\|_\infty^{\gamma-\delta} } \, \left\|\rho^{\gamma-\delta} u_x\right\|_2 \, ds \\
			&\leq C T e^{CT\left\|\rho\right\|_\infty}\left\|\rho_x\right\|_\infty \int_{0}^{t}\left\|\rho\right\|_\infty^{\gamma-\delta}\left\| u_x\right\|_2 \, ds,
		\end{align*}		
		
		Putting the estimates of $J_1$--$J_6$ into \eqref{eq:vx}, one has
		\begin{align*}
			\left\|v_x\right\|_2 \leq C.
		\end{align*}
		Then using Proposition \ref{prop:3.4} yields
		\begin{align*}
			\|\rho^{\delta}_{xx}\|_2\lesssim\|v_x-u_x\|_2\lesssim \|v_x\|_2+\|u_x\|_2\leq C.
		\end{align*}
		Thus, the proof of the proposition is finished.
	\end{proof}
	
	\begin{proposition}\label{prop:3.6}
		Under the assumptions of Proposition \ref{prop:3.1} and condition \eqref{Nov26-2}, it holds that
		\begin{align}
			\sup_{0\leq t \leq T} \left(\|u_t \|_2^2+\|\rho^{\frac{\delta+1}{2}} u_{xx} \|_2^2\right)+\int_{0}^{T}\int u_{xt}^2+\rho^4u_{xxx}^2\leq C,\\
			\sup_{0\leq t \leq T}\|\rho_{xt} \|_2^2+\int_{0}^{T}\|\rho_{xt}\|_\infty\, ds\leq C,
		\end{align}
		where $C$ is a positive constant depending only on $\gamma$, $\delta$, $\|\rho_0\|_\infty$, $\|(\rho_0^\delta)'\|_\infty$, $\|(\rho_0^\delta)''\|_{L^2}$, $\|u_0\|_{H^1}$, and $\|\rho_0^\frac{\delta-2}{2}u_0''\|_{L^2}$.
		\begin{proof}
			Differentiating \eqref{eq:ns}\(_2\) with respect to \(t\), multiplying by \(u_t\), and integrating over \([0, m_0]\), we deduce from \eqref{eq:ns}\(_2\), integration by parts, and Hölder's inequality that
			\begin{align*}
				\frac{1}{2}\frac{d}{dt}\| u_t\|_2^2+\int_{0}^{m_0} \rho^{\delta+1}u_{xt}^2&=A\gamma\int_{0}^{m_0}\rho^{\gamma-1}\rho_tu_{xt}-(\delta+1)\int_{0}^{m_0}\rho^\delta\rho_t u_xu_{xt}\\
				&\lesssim \int_{0}^{m_0}\left|\rho^{\gamma+1}u_xu_{xt}\right|+\int_{0}^{m_0}\left|\rho^{\delta+2} u_x^2 u_{xt}\right|\\
				&\lesssim\|\rho\|_\infty^{\gamma+\frac{1-\delta}{2}}\|u_x\|_2\|\rho^\frac{\delta+1}{2} u_{xt}\|_2+\|\rho^{\frac{\delta+3}{2}}u_x\|_\infty \| u_x\|_2\|\rho^\frac{\delta+1}{2} u_{xt}\|_2\\
				&\leq \epsilon\|\rho^\frac{\delta+1}{2}u_{xt}\|_2^2+C_\epsilon\|u_x\|_2^2,
			\end{align*}
			thus, which implies
			\begin{align}\label{eq:ut ineq}
				\frac{d}{dt}\| u_t\|_2^2+\int_{0}^{m_0} \rho^2u_{xt}^2\leq C\|u_x\|_2^2.
			\end{align}
			Consequently, integrating \eqref{eq:ut ineq} over \([0, t]\) and applying Proposition \ref{prop:3.4}, one obtains
			\begin{align*}
				\| u_t\|_2^2+\int_{0}^{t}\int_{0}^{m_0} \rho^2 u_{xt}^2\leq C.
			\end{align*}
			
			Differentiating \eqref{eq:ns}\(_2\) with respect to \(x\), multiplying by \(u_{xt}\), and integrating over \([0, m_0]\), we obtain, by integration by parts and Hölder's inequality
			\begin{equation}
				\begin{aligned}
					\frac{1}{2}\frac{d}{dt}\|\rho^\frac{\delta+1}{2} u_{xx}\|_2^2+\int_{0}^{m_0}u_{xt}^2
					= -\gamma\int_{0}^{m_0}\bigl(\rho^{\gamma-1}\rho_x\bigr)_x u_{xt} + \frac{\delta+1}{2}\int_{0}^{m_0}\rho^{\delta}\rho_t u_{xx}^2
					\lesssim \sum_{i=7}^{9} J_i.
				\end{aligned}\label{3.23}
			\end{equation}
			
			Now, we establish an estimate for \(\|\rho^{2\delta-1}\rho_{xx}\|_2\), which will be utilized in the estimates of \(J_8\). It follows from Proposition \ref{prop:3.5} that \(\rho^\delta_{xx} \in L^\infty(0,T; L^2)\), thus, we obtain
			\begin{equation}
				\begin{aligned}
					\|\rho^{2\delta-1}\rho_{xx}\|_2&=\frac{1}{\delta}\|\rho^\delta (\rho^\delta)_{xx}-\delta(\delta-1)\rho^{2\delta-2}\rho_x^2\|_2\\
					&\lesssim \|\rho^\delta (\rho^\delta)_{xx}\|_2+\|\rho^{\delta-2}\rho_x^2\|_2\\
					&\lesssim \|\rho\|_\infty^\delta\|\rho^\delta_{xx}\|_2+\|\rho^\delta_x\|_\infty^2.
				\end{aligned}\label{3.24}
			\end{equation}
			
			Then, we give the estimates of $J_7$--$J_9$.
			\begin{align*}
				J_7&=\int_{0}^{m_0}\bigl|\rho^{\gamma-2}\rho_x^2u_{xt}\bigr|\\
				&\leq \|\rho\|_\infty^{\gamma-2\delta}\|\rho^{\delta-1}\rho_x\|_\infty^2\int_{0}^{m_0}\bigl| u_{xt} \bigl| \\
				&\leq \|\rho\|_\infty^{\gamma-2\delta}\|\rho^{\delta-1}\rho_x\|_\infty^2\left(\epsilon\|u_{xt}\|_2^2+\frac{1}{\epsilon} \right), \\
				J_8&=\int_{0}^{m_0}\bigl|\rho^{\gamma-1}\rho_{xx}u_{xt}\bigr|\\
				&\leq \|\rho\|_\infty^{\gamma-2\delta}\int_{0}^{m_0}\bigl|\rho^{2\delta-1}\rho_{xx} u_{xt}\bigl|\\
				&\leq \|\rho\|_\infty^{\gamma-2\delta}\left(\epsilon\|u_{xt}\|_2^2+\frac{1}{\epsilon}\|\rho^{2\delta-1}\rho_{xx}\|_2^2\right),\\
				J_9&=\int_{0}^{m_0}\bigl|\rho^{\delta+2} u_x u_{xx}^2\bigl|\\
				&\leq \|\rho^{\frac{\delta+3}{2}} u_x \|_\infty\|\rho^{\frac{\delta+1}{2}} u_{xx}\|_2^2.
			\end{align*}

			Thus, from \eqref{3.23}--\eqref{3.24}, the above inequalities for $J_7$--$J_9$, and Gronwall's inequality, we obtain
			\[\|\rho^{\frac{\delta+1}{2}} u_{xx}\|_2^2 + \int_{0}^{t}\int_{0}^{m_0}u_{xt}^2 \leq C.\]
			Differentiating $\eqref{eq:ns}_2$ with respect to $x$ yields
			\begin{align}\label{3.25}
				\rho^{\delta+1}u_{xxx}=u_{xt}+A(\rho^\gamma)_{xx}-(\rho^{\delta+1})_{xx}u_x-(\delta+1)\rho^\delta\rho_xu_{xx},
			\end{align}
			thus we obtain,
			\begin{align*}
				\|\rho^{\delta+1}u_{xxx}\|_2&\lesssim\|u_{xt}\|_2+\|\rho^{\gamma-1}\rho_{xx}\|_2+\|\rho^{\gamma-2}\rho_x^2\|_2+\|\rho^\delta\rho_xu_{xx}\|_2+\|\rho^\delta\rho_{xx}u_x\|_2+\|\rho^{\delta-1}\rho_x^2u_x\|_2\\
				&\lesssim \|u_{xt}\|_2+\|\rho\|_\infty^{\gamma-2\delta}\|\rho^{2\delta-1}\rho_{xx}\|_2+\|\rho\|_\infty^{\gamma-2\delta}\|\rho^{\delta-1}\rho_x\|_\infty^2+\|\rho\|_\infty^{\frac{1-\delta}{2}}\|\rho^{\delta-1}\rho_x\|_\infty\|\rho^\frac{\delta+1}{2} u_{xx}\|_2\\
				&+\|\rho u_x\|_\infty\|\rho_{xx}\|_2+\|\rho_x\|_\infty^2\|u_x\|_2\\
				&\leq C.
			\end{align*}
			Differentiating $\eqref{eq:ns}_1$ with respect to $x$, we obtain
			\[
			\rho_{xt} = -2\rho\rho_x u_x + \rho^2 u_{xx}.
			\]
			Hence, by Propositions \ref{prop:3.2}--\ref{prop:3.6}, we have
			\begin{align*}
				&\|\rho_{xt}\|_{L^2}^2 + \int_0^t \|\rho_{xt}\|_{L^\infty} \,ds \\
				&= \bigl\| -2\rho\rho_x u_x + \rho^2 u_{xx} \bigr\|_{L^2}^2
				+ \int_0^t \bigl\| -2\rho\rho_x u_x + \rho^2 u_{xx} \bigr\|_{L^\infty} \,ds \\
				&\lesssim \bigl( \|\rho_x\|_{L^\infty} \|\rho u_x\|_{L^2}
				+ \|\rho\|_{L^\infty} \|\rho u_{xx}\|_{L^2} \bigr)^2 \\
				&\quad + \int_0^t \Bigl( \|\rho_x\|_{L^\infty} \|\rho u_x\|_{L^\infty}
				+ \|\rho\|_{L^\infty} \|\rho u_{xx}\|_{L^\infty} \Bigr) \,ds \\
				&\leq C.
			\end{align*}
			The proof of the proposition is completed.
		\end{proof}
	\end{proposition}
	
	Now we transform the estimates obtained above into ones  in Eulerian coordinates. Before that, we establish the following two lemmas.
	\begin{lemma}\label{lem3.1}
		Under the assumptions of Proposition \ref{prop:3.1}, it holds that
		\begin{align}
			\sup_{0\leq t \leq T}\|\frac{u}{\sqrt{\rho}}\|_2^2+\int_{0}^{T}\int_{0}^{m_0} \rho^\delta u_x^2 \leq C,\\
			\sup_{0\leq t \leq T}\|\frac{u_t}{\sqrt{\rho}}\|_2^2+\int_{0}^{T}\int_{0}^{m_0} \rho^\delta u_{xt}^2 \leq C,
		\end{align}
		where $C$ is a positive constant depending only on $\|\frac{u_0}{\sqrt{\rho_0}}\|_2$.
	\end{lemma}
	\begin{proof}
		Multiplying $\eqref{eq:ns}_2$ by $\frac{u}{\rho}$ and integrating over $[0,m_0]$ respect to $x$, we have
		\begin{align}\label{eq:u/rho inequality}
			\frac{1}{2}\frac{d}{dt}\|\frac{u}{\sqrt{\rho}}\|_2^2+\int_{0}^{m_0} \rho^\delta u_x^2&=\frac{A\gamma}{\gamma-1}\int_{0}^{m_0}\rho^{\gamma-1}u_x + \int_{0}^{m_0} \rho^{\delta-1}\rho_x u u_x +\frac{1}{2}\int_{0}^{m_0} \frac{\rho_t u^2}{\rho^2}\nonumber\\
			&\lesssim \int_{0}^{m_0} u_x^2 +\int_{0}^{m_0}u_x +\int_{0}^{m_0} |u^2 u_x|\nonumber\\
			&\lesssim \|u_x\|_2^2+1 .
		\end{align}
		Thus, integrating \eqref{eq:u/rho inequality} over $(0,t)$, we deduce that
		\[
		\|\frac{u}{\sqrt{\rho}}\|_2^2+\int_{0}^{t}\int_{0}^{m_0} \rho^\delta u_x^2 \leq C(\int_{0}^{t} \|u_x\|_2^2+t )\leq C,
		\]
		Differentiating $\eqref{eq:ns}_2$ with respect to t, multiplying by $\frac{u_t}{\rho}$ and integrating over $[0,m_0]$, we have
		\begin{align*}
			\frac{1}{2}\frac{d}{dt}\|\frac{u_t}{\sqrt{\rho}}\|_2^2 + \int_{0}^{m_0} \rho^\delta u_{xt}^2 &=-\int_{0}^{m_0} p_{xt}u_{tt} +\frac{1}{2}\int_{0}^{m_0} \frac{\rho_t u_t^2}{\rho^2}+\int_{0}^{m_0}\rho^{\delta-1}\rho_xu_tu_{xt}\\
			&-(\delta+1)\int_{0}^{m_0}\rho^\delta\rho_tu_x\left(\frac{u_t}{\rho}\right)_x \\
			&=\gamma\int_{0}^{m_0} \left(\rho^{\gamma+1} u_x\right)_tu_{xt}-\frac{1}{2}\int_{0}^{m_0} u_x u_t^2+\int_{0}^{m_0}\rho^{\delta-1}\rho_xu_tu_{xt} \\
			&-(\delta+1)\int_{0}^{m_0}\rho^\delta\rho_tu_x \left(\frac{u_{xt}}{\rho}-\frac{\rho_x u_t}{\rho^2}\right)\\
			&\lesssim \int_{0}^{m_0} \rho^{\gamma+1}u_{xt}^2 +\int_{0}^{m_0} |\rho^{\gamma+2}u_x^2 u_{xt}| +\|\rho u_x\|_\infty \int_{0}^{m_0} \frac{u_t^2}{\rho} +\int_{0}^{m_0} |\rho^{\delta+1}u_x^2 u_{xt}|\\
			&+ \int_{0}^{m_0}|\rho^\delta\rho_xu_xu_t|+\int_{0}^{m_0} |\rho^{\delta-1}\rho_xu_tu_{xt}|\\
			&\lesssim \|\frac{u_t}{\sqrt{\rho}}\|_2^2+ \|u_{xt}\|_2^2 +\|u_x\|_2^2 +\|u_t\|_2^2.
		\end{align*}
		Since
		\[
		\frac{u_t}{\sqrt{\rho_0}} = -\frac{p_x}{\sqrt{\rho_0}}+\frac{\rho^{\delta+1}u_{xx}}{\sqrt{\rho_0}}-(\delta+1)\frac{\rho^\delta \rho_x u_x}{\sqrt{\rho_0}},
		\]
		it follows from \eqref{1.14} that
		\[
		\lim \sup_{s \rightarrow 0} |\frac{u_t}{\sqrt{\rho_0}}(s)|_2 \leq C ( \|\rho_0^{\gamma-\delta-\frac{1}{2}}\|_\infty \|(\rho_0^\delta)'\|_\infty+\|\rho_0\|_\infty^\frac{\delta}{2}\|\rho_0^\frac{\delta+1}{2}\|_2 +\|\rho_0\|_\infty^\frac{1}{2} \|(\rho_0^\delta)'\|_\infty \|u_0'\|_2) \leq C.
		\]
		Then, by Gronwall's inequality, we have
		\[
		\|\frac{u_t}{\sqrt{\rho}}\|_2^2+\int_{0}^{t}\int_{0}^{m_0} \rho^\delta u_{xt}^2 \leq C.
		\]
		The proof of the lemma is finished.
	\end{proof}
	
	\begin{lemma}\label{lem:3.2}
		Under the assumptions of Proposition \ref{prop:3.5}, it holds that
		\begin{align}
			\sup_{0\leq t \leq T} \|\rho^\frac{\delta+1}{2} u_{xt}\|_2^2+\int_{0}^{m_0} u_{tt}^2 dx \leq C ,\\
			\sup_{0\leq t \leq T} \|\rho^{2\delta-1}\rho_{xx}\|_2 \leq C,
		\end{align}
		where $C$ is a positive constant depending only on $\gamma$, $\delta$, $\|\rho_0\|_\infty$, $\|(\rho_0^\delta)'\|_\infty$, $\|(\rho_0^\delta)''\|_{L^2}$, $\|u_0\|_{H^1}$, $\|\rho_0^\frac{\delta-2}{2}u_0''\|_{L^2}$ and $\|\rho_0^\frac{\delta+1}{2}u_0''\|_2$.
	\end{lemma}
	\begin{proof}
		Differentiating $\eqref{eq:ns}_2$ with respect to both $x$ and $t$, multiplying $u_{tt}$ and integrating over $[0,m_0]$, we obtain, by integration by parts
		\begin{align*}
			\frac{1}{2}\frac{d}{dt} \int_{0}^{m_0} \rho^{\delta+1} u_{xt}^2 + \int_{0}^{m_0} u_{tt}^2&=-\int_{0}^{m_0} p_{xt}u_{tt} -(\delta+1)\int_{0}^{m_0} \rho^\delta \rho_t u_x u_{ttx} +\frac{\delta+1}{2}\int_{0}^{m_0} \rho^\delta \rho_t u_{xt}^2\\
			&=-\gamma\int_{0}^{m_0} \left[\rho^{\gamma+1}u_{xx}+(\gamma+1)\rho^\gamma\rho_x u_x\right]u_{tt} +(\delta+1)\int_{0}^{m_0} \rho^{\delta+2} u_x^2 u_{ttx}\\
			&-\frac{\delta+1}{2}\int_{0}^{m_0} \rho^{\delta+2} u_x u_{xt}^2\\
			&= -\gamma\int_{0}^{m_0} \left[\rho^{\gamma+1}u_{xx}+(\gamma+1)\rho^\gamma\rho_x u_x\right]u_{tt}+(\delta+1)(\delta+2) \int_{0}^{m_0} \rho^{\delta+3} u_x^3 u_{xt}  \\
			& -2(\delta+1)\int_{0}^{m_0} \rho^{\delta+2} u_x u_{xt}^2  -\frac{\delta+1}{2}\int_{0}^{m_0} \rho^{\delta+2} u_x u_{xt}^2  \\
			&\lesssim \sum_{i=10}^{13} J_i,
		\end{align*}
		where $J_{10}$--$J_{13}$ can be estimated as follows:
		\begin{align*}
			J_{10} &= \int_{0}^{m_0} |\rho^{\gamma+1} u_{xx} u_{tt}| \\
			&\leq 4\|\rho^{2(\gamma+1)}u_{xx}\|_2^2 +\frac{1}{4} \|u_{tt}\|_2^2,\\
			J_{11} &= \int_{0}^{m_0}|\rho^\gamma \rho_x u_x u_{tt}|\\
			&\leq 4\|\rho\|_\infty^\gamma \|\rho_x\|_\infty \|u_x\|_2^2 +\frac{1}{4} \|u_{tt}\|_2^2,\\
			J_{12} &= \int_{0}^{m_0} |\rho^{\delta+3} u_x^3 u_{xt} |\\
			& \leq \|\rho\|_\infty^\frac{\delta+1}{2} \|\rho u_x\|_\infty^2 (\|u_x\|_2^2+\|\rho^\frac{\delta+1}{2} u_{xt}\|_2^2), \\
			J_{13} &= \int_{0}^{m_0} |\rho^{\delta+2} u_x u_{xt}^2|\\
			& \leq \|\rho^\frac{\delta+3}{2} u_x\|_\infty \|\rho^\frac{\delta+1}{2} u_{xt}\|_2^2.
		\end{align*}
		Then, combining the estimates for \(J_{10}\)--\(J_{13}\) and Propositions \ref{prop:3.2}--\ref{prop:3.6}, we obtain
		\begin{align}\label{3.32}
			\frac{d}{dt} \|\rho^\frac{\delta+1}{2} u_{xt}\|_2^2 +\int_{0}^{m_0} u_{tt}^2 \leq C \left(\|\rho^\frac{\delta+1}{2} u_{xt}\|_2^2+\|u_{x}\|_2^2+\|\rho^\frac{\delta+1}{2} u_{xx}\|_2^2\right).
		\end{align}
		Applying Gronwall's inequality to \eqref{3.32}, and using Propositions \ref{prop:3.2}--\ref{prop:3.6}, we conclude that
		\[
		\sup_{0\leq t \leq T} \|\rho^\frac{\delta+1}{2} u_{xt}\|_2^2+\int_{0}^{m_0} u_{tt}^2 \leq C.
		\]
		By Proposition \ref{prop:3.5}, we have
		\begin{align*}
			\|\rho^{2\delta-1}\rho_{xx}\|_2 = \|\frac{\rho}{\delta}[\rho^\delta_{xx}-\delta(\delta-1)\rho^{\delta-2}\rho_x^2]\|_2\lesssim \|\rho_{xx}^\delta\|_2+\|\rho_x^2\|_2\leq C.
		\end{align*}
		The proof of the lemma is completed.
	\end{proof}
	
	Now, we are ready to summarize the results of Propositions \ref{prop:3.1}--\ref{prop:3.6} and reformulate them in the Eulerian coordinates.	
	\begin{corollary}\label{cor:3.1}
		Under the assumptions of Theorem \ref{thm1}, 
		
		Then, the following two hold:
		\\
		\\
		(i) For any  $T>0$, Cauchy problem \eqref{eq:N_S_system}-\eqref{1.3} has a regular solution satisfy
		\begin{equation}
			\begin{aligned}
				\|\rho\|_{L^\infty([0,T];H^1(\mathbb{R}))} + \|\rho_y\|_{L^\infty([0,T];L^\infty(\mathbb{R}))} +\|\rho_\tau\|_ {L^\infty([0,T];L^2(\mathbb{R}))\cap L^2([0,T];H^1(\mathbb{R}))} &\leq C,\\
				\|u\|_{L^\infty([0,T];H^1(\mathbb{R}))\cap L^2([0,T];H^2(\mathbb{R}))} + \|u_\tau\|_{L^\infty([0,T];L^2(\mathbb{R}))} &\leq C,		
			\end{aligned}
		\end{equation}
		where \(C\) is the same as that in Propositions \ref{prop:3.1} and \ref{prop:3.4}.
		\\
		(ii) Assume in addition that $(\rho_0,u_0)$ satisfies \eqref{Nov26-2}. Then, $(\rho,u)$ has the additional regularities
		\begin{align}
			\begin{aligned}
				\|\rho_{yy}\|_{L^\infty ([0,T];L^2(\mathbb{R}))} + \|\rho_{y\tau}\|_{L^\infty([0,T];L^2(\mathbb{R}))} &\leq C,\\
				\|u_{y}\|_{L^\infty([0,T];H^1(\mathbb{R}))\cap L^2([0,T];H^2(\mathbb{R}))} + \|\rho^\frac{\delta}{2} u_{y\tau}\|_{L^\infty([0,T];L^2(\mathbb{R}))} &\leq C,
			\end{aligned}
		\end{align}
		where \(C\) is the same as that in Propositions \ref{prop:3.5} and \ref{prop:3.6}.
	\end{corollary}
	\begin{proof}
		It is easy to verify that, for a smooth function $f$,
		\begin{align}\label{3.35}
			f_y=\rho f_x,\qquad f_\tau +uf_x=f_t,
		\end{align}
		where $(y,\tau)$ and $(x,t)$ denote the Eulerian and
		particle Lagrangian space-time coordinates, respectively.
		First, by Lemma \ref{lem3.1}, one has
		\begin{align}\label{3.36}
			\int_{\mathbb{R}} u^2(y,\tau) dy
			&=\int_{0}^{m_0} \frac{u^2(x,t)}{\rho} dx \leq C, \nonumber\\
			\int_{\mathbb{R}} u_y^2(y,\tau) dy
			&=\int_{0}^{m_0} \frac{1}{\rho} (\rho u_x)^2 dx= \int_{0}^{m_0} \rho u_x^2 dx \leq C , \nonumber\\
			\int_{\mathbb{R}} u_\tau^2(y,\tau) dy
			&=\int_{0}^{m_0} \frac{1}{\rho}|u_t-\rho uu_x|^2 dx\leq C\int_{0}^{m_0}\frac{u_t^2}{\rho}+|\rho u^2u_x^2| \leq C.
		\end{align}
		
		On the other hand, by Proposition \ref{prop:3.4}, we have
		\begin{align}
			\begin{split}
				\int_{0}^{t}\int_{\mathbb{R}} u_{yy}^2 dyd\tau &=\int_{0}^{t}\int_{0}^{m_0} \frac{1}{\rho} (\rho\rho_xu_x+\rho^2 u_{xx})^2dxds\\
				& \leq \int_{0}^{t}\int_{0}^{m_0} \rho \rho_x^2 u_x^2 +\rho^3 u_{xx}^2 dxds\\
				& \leq C\left(\int_{0}^{t}\|u_x\|_2^2+\|\rho^\frac{\delta+1}{2} u_{xx}\|_2^2ds\right)\\
				& \leq C,
			\end{split}
		\end{align}
		and
		\begin{align}
			\begin{split}
				\int_{\mathbb{R}} \rho^\delta u_{y\tau}^2 dy &=\int_{0}^{m_0} \rho^{\delta-1} |\rho(u_t-\rho uu_x)_x|^2 dx,\\
				&\leq C\int_{0}^{m_0} \rho^{\delta+1} u_{xt}^2 + \rho^{\delta+1}(\rho_x u u_x +\rho u_x^2 + \rho u u_{xx})^2 dx\\
				&\lesssim \|\sqrt{\rho}u_{xt}\|_2^2 + \|\rho\|_\infty^{\delta+1} \big( \|\rho_x\|_\infty^2\|u\|_\infty^2\|u_x\|_2^2\\
				&+\|\rho u_x\|_\infty^2 \|u_x\|_2^2 + \|u\|_\infty \|\rho u_{xx}\|_2^2 \big),\\
				&\leq C.
			\end{split}
		\end{align}
		Similarly, we can obtain
		\begin{align}
			\begin{split}\label{3.41}
				\int_{\mathbb{R}} u_{yyy}^2 dy &=\int_{0}^{m_0} \frac{1}{\rho} (3\rho^2\rho_x u_{xx}+\rho^2\rho_{xx}u_x +\rho\rho_x^2u_x +\rho^3u_{xxx} )^2 dx\\
				& \leq \sum_{i=14}^{17} J_i,
			\end{split}
		\end{align}
		where $J_{14}$--$J_{17}$ can be estimated as follows:
		\begin{align*}
			J_{14} &= 9\int_{0}^{m_0} |\rho^3 \rho_x^2 u_{xx}^2| dx\\
			&9\leq \|\rho\|_\infty^{2-\delta}\|\rho_x\|_\infty^2 \|\rho^\frac{\delta+1}{2} u_{xx}^2\|_2^2,\\
			J_{15} &= \int_{0}^{m_0} |\rho^3 \rho_{xx}^2 u_x^2| dx\\
			&\leq \|\rho\|_\infty^{4-2\delta}\|\rho^{2\delta-1}\rho_{xx}\|_2^2 \|u_{x}\|_2^2,\\
			J_{16} & =\int_{0}^{m_0} |\rho \rho_x^4u_x^2| dx\\
			&\leq \|\rho\|_\infty\|\rho_x\|_\infty^4\|u_x\|_2^2,\\
			J_{17} &= \int_{0}^{m_0} |\rho^5 u_{xxx}^2| dx \\
			&\leq \|\rho\|_\infty^{3-2\delta}\|\rho^{\delta+1}u_{xxx}\|_2^2.
		\end{align*}
		
		By \eqref{3.25}, we deduce that
		\begin{align}\label{3.42}
			\|\rho^\frac{3(\delta+1)}{2}u_{xxx}\|_2 \lesssim \sum_{i=18}^{23} J_{i},
		\end{align}
		where the $J_{18}-J_{23}$ are given as follows:
		\begin{align*}
			J_{18} &= \|\rho^\frac{\delta+1}{2} u_{xt}\|_2,\\
			J_{19} &= \|\rho^{\gamma+\frac{\delta-1}{2}}\rho_{xx}\|_2,\\
			J_{20} &= \|\rho^{\gamma+\frac{\delta-3}{2}} \rho_x^2\|_2,\\
			J_{21} &= \|\rho^\frac{3\delta+1}{2}\rho_{xx} u_x\|_2,\\
			J_{22} &= \|\rho^\frac{3\delta-1}{2}\rho_x^2 u_x\|_2,\\
			J_{23} &= \|\rho^\frac{3\delta+1}{2}\rho_x u_{xx}\|_2.\\
		\end{align*}
		By Lemma \ref{lem:3.2}, we know that $J_{18}$ has upper bounded, so we only to show that $J_{19}-J_{23}$ also has upper bounded.
		\begin{align*}
			J_{19} &\leq \|\rho\|_\infty^{\gamma-\frac{3\delta-1}{2}}\|\rho^{2\delta-1}\rho_{xx}\|_2 \leq C,\\
			J_{20} &\leq \|\rho^{\delta-1}\rho_x\|_\infty^2 \|\rho^{\gamma-\frac{3\delta-1}{2}}\|_2 \leq C,\\
			J_{21} &\leq \|\rho\|_\infty^\frac{1-\delta}{2} \|\rho u_x\|_\infty\|\rho^{2\delta-1}\rho_{xx}\|_2 \leq C,\\
			J_{22} &\leq \|\rho\|_\infty^\frac{5-\delta}{2}\|\rho^{\delta-1}\rho_x\|_\infty^2 \|u_x\|_2 \leq C,\\
			J_{23} &\leq \|\rho\|_\infty\|\rho^{\delta-1}\rho_x\|_\infty \|\rho^\frac{\delta+1}{2} u_{xx}\|_2 \leq C.
		\end{align*}
		Then, by \eqref{3.42}, we obtain
		\[
		\|\rho^\frac{3(\delta+1)}{2}u_{xxx}\|_{L^2(0,T;L^2)} \leq C,
		\]
		thus,
		\[
		J_{17}\leq \|\rho\|_{L^(0,T;L^\infty)}^{2-3\delta}\|\rho^\frac{3(\delta+1)}{2}u_{xxx}\|_{L^2(0,T;L^2)}^2 .
		\]
		Combining \eqref{3.41}, we have
		\[
		\int_{0}^{\tau}\int_{\mathbb{R}} u^2_{yyy} dy \leq C.
		\]
		
		Next, we establish the Eulerian regularity of the density.
		
		It follows directly from Proposition \ref{prop:3.2} that
		$\rho\in L^\infty(0,T;L^\infty(\mathbb{R}))$.
		Moreover, Proposition \ref{prop:3.3} and
		Lemma \ref{lem:3.2} imply that
		\begin{align*}
			\|\rho_y\|_{L^\infty(0,T;L^2(\mathbb{R})\cap L^\infty(\mathbb{R}))}
			&=\|\rho\rho_x\|_{L^\infty(0,T;L^2(\mathbb{R})\cap L^\infty(\mathbb{R}))}
			\leq C.
		\end{align*}
		Furthermore, we have
		\begin{equation*}
			\begin{aligned}
				\int_{\mathbb{R}}\rho_{yy}^2\,dy
				&=\int_0^{m_0}\frac{1}{\rho}
				\left[\rho(\rho\rho_x)_x\right]^2\,dx\\
				&\leq C\int_0^{m_0}
				\left(\rho^3\rho_{xx}^2
				+\rho\rho_x^4\right)\,dx\\
				&\leq C\left(
				\|\rho^{2\delta-1}\rho_{xx}\|_2^2+1
				\right)\\
				&\leq C.
			\end{aligned}
		\end{equation*}
		Similarly, we obtain
		\begin{equation*}
			\begin{aligned}
				\int_{\mathbb{R}}\rho_{y\tau}^2\,dy
				&=\int_0^{m_0}\rho
				\left[(\rho_t-\rho u\rho_x)_x\right]^2\,dx\\
				&\lesssim
				\|\rho\|_\infty\|\rho_{xt}\|_2^2
				+\|\rho\|_\infty\|u\|_\infty^2
				\|\rho_x\|_\infty^2\|\rho_x\|_2^2\\
				&\quad
				+\|\rho\|_\infty^3
				\|\rho_x\|_\infty^2\|u_x\|_2^2\\
				&\quad
				+\|\rho\|_\infty^{4-2\delta}
				\|u\|_\infty
				\|\rho^{2\delta-1}\rho_{xx}\|_2^2\\
				&\leq C.
			\end{aligned}
		\end{equation*}
		where, we have used \eqref{3.24}.
		The proof of the corollary is complete.
		
	\end{proof}
	
	\begingroup
	Now, we can prove Theorem \ref{thm2}:
	\renewcommand{\proofname}{Proof of Theorem \ref{thm2}}
	\begin{proof}
		By Theorem \ref{thm1}, there is a regular $(\rho,u)$ to the Cauchy problem \eqref{eq:N_S_system}-\eqref{1.3}, on $(0,T_0)\times [0,m_0]$, for some positive time $T_0$. Extend this local regular solution to the maximal time of existence $T_M$. Then, $(\rho,u)$ is a regular solution to the Cauchy problem \eqref{eq:N_S_system}-\eqref{1.3}, on $(0,T_0)\times \mathbb{R}$, for any $T\in(0,T_M)$. Then we claim that $T_M=\infty$. Otherwise, if $T_M<\infty$, by Corollary \ref{cor:3.1}, it follows that
		\begin{align*}
			\sup_{0\leq t \leq T} \bigl( \big\| (\rho, u) \big\|_{H^1}, \|(\rho_\tau,\rho_{y\tau},\rho^\frac{\delta}{2}u_{y\tau})\|_2 \bigl) \leq C,\\
			\int_{0}^{T} \big(\|(u_{yy},\rho_{y\tau})\|_2^2\big) \leq C,
		\end{align*}
		for any $T\in [0,T_M)$, where C is a positive constant depending only on $\gamma,\delta$, $\|\rho_0\|_{L^1}$, $\|(\rho_0^{\delta-1})'\|_\infty,\|u_0\|_{H^1}$, and $T$, and this constant $C$, viewing as a function of $T$, is a continuously increasing with respect to $T\in [0,\infty)$. Since $T_M$ is a finite positive number, the positive constants in the above are actually independent of $T\in (0,T_M)$. Thanks to the above estimates, one can obtain that
		\[
		\big(\|\rho\|_\infty + \|u\|_\infty\big)\big(T_1\big) \leq C_0
		\]
		for a positive constant $C_0$ independent of $T_1\in (0,T_M)$. Therefore, by Theorem \ref{thm1}, there is a positive time $t_0$, such that, starting from time $T_M-\frac{t_0}{2}$, one can extend the strong solution ($\rho$,u) uniquely to another time $T_M-\frac{t_0}{2}+t_0=T_M+\frac{t_0}{2}>T_M$, which contradicts to the definition of $T_M$. Therefore, $T_M=\infty$ and thus, one obtains a unique global regular solution to the Cauchy problem \eqref{eq:N_S_system}-\eqref{1.3}.

	\end{proof}

	\endgroup

	\section{Non-existence of regular solutions}
	In this section, we prove that when the initial density decays sufficiently fast at infinity, the system\eqref{eq:N_S_system}-\eqref{1.3} admits no solution in the non-homogeneous Sobolev spaces. In fact, we can prove that the \(L^2\) norm of \(v\) will blow up instantaneously. It is worth noting that in Section 3, the spatial and temporal variables in mass coordinates are denoted by \(x\) and \(t\), whereas in this section, we still use $(x,t)$ to be the spatial and temporal variables in particle Lagrangian coordinates (see \eqref{eq:particle-flow} for details).
	
	We first establish a Hopf-type lemma as follows.
	\begin{proposition}
		\label{lem:hopf}
		Let $z_0,T>0$ and let
		$W\in C_{\rm loc}^{2,1}((0,z_0)\times(0,T))$ satisfy
		\begin{align*}
			W(z,t)>0,
			\qquad
			(z,t)\in(0,z_0)\times(0,T),
		\end{align*}
		and
		\begin{align*}
			\mathscr{L}W
			:=
			-W_{zz}
			+a_0(z,t)W_t
			+b(z,t)W_z
			=
			F(z,t)\geq0.
		\end{align*}
		Assume that $a_0$, $b$, and $F$ are finite-valued functions in $(0,z_0)\times(0,T)$ and that $a_0(z,t)>0$.
		Assume further that for every $\tau \in (0,T)$, there exist $\delta_{\tau} >0$, $m_{\tau} \in (0,1)$ and $C_{\tau} >0$ such that
		\begin{align*}
			b(z,t)\leq0
		\end{align*}
		and
		\begin{align}\label{eq:hopf-coefficient}
			a_0(z,t)z^{m_{\tau}}
			\leq
			C_{\tau}\bigl(-b(z,t)\bigr),
		\end{align}
		when $0<z<\delta_{\tau}$ and $|t-\tau|<\delta_{\tau}$.
		Then, for every $\tau\in(0,T)$,
		\begin{align}
			\liminf_{z\to0^+}
			\frac{W(z,\tau)}{z}
			>0.
			\label{eq:hopf-conclusion}
		\end{align}
	\end{proposition}

	\begin{proof}
		Fix $\tau\in(0,T)$. Let $\delta_\tau>0$,
		$m=m_\tau\in(0,1)$, and $C_\tau>0$ be as in the
		assumptions. Choose
		\begin{align*}
			p>\frac{2}{1-m},
			\qquad k=1-\frac1p.
		\end{align*}
		Then $k>m$ and $2k-m>1$.
		
		Let $\delta>0$ be sufficiently small such that
		$\delta<\min\{\delta_\tau,\tau,z_0\}$.
		Choose $r>0$ such that $r<\delta$ and
		$r^{2/p}<\delta/2$. Define
		\begin{align*}
			D_r=\big\{(z,t):\,
			0<z<r/2,\ t<\tau,\
			(z-r)^2+(\tau-t)^p<r^2\big\}.
		\end{align*}
		For $(z,t)\in D_r$, we have
		\begin{align*}
			0<\tau-t
			<\bigl(2rz-z^2\bigr)^{1/p}
			<r^{2/p}<\frac{\delta}{2}.
		\end{align*}
		Thus $D_r\subset(0,z_0)\times(0,T)$,
		and the assumptions on $a_0$ and $b$ hold in $D_r$.
		
		Define
		\begin{align*}
			Q(z,t)=(z-r)^2+(\tau-t)^p,\qquad
			\psi(z,t)=e^{-\zeta Q(z,t)}-e^{-\zeta r^2},
		\end{align*}
		where $\zeta>0$ will be chosen later.
		Since $Q<r^2$ in $D_r$, we have $\psi>0$ in $D_r$.
		
		Direct calculation gives
		\begin{align*}
			\mathscr L\psi
			=-\psi_{zz}+a_0\psi_t+b\psi_z
			=\zeta e^{-\zeta Q}
			\Bigl[
			2-4\zeta(z-r)^2
			+a_0p(\tau-t)^{p-1}
			-2b(z-r)
			\Bigr].
		\end{align*}
		
		For $(z,t)\in D_r$, we have
		\begin{align*}
			(\tau-t)^p
			<r^2-(z-r)^2
			=2rz-z^2
			\le 2rz.
		\end{align*}
		By the assumption on $a_0$ and $b$, we obtain
		\begin{align*}
			p(\tau-t)^{p-1}a_0
			\le p(2rz)^k a_0
			\le C_\tau p(2r)^k z^{k-m}(-b)
			\le C_p r^{2k-m}(-b),
		\end{align*}
		where $C_p=2^m pC_\tau$.
		
		Since $2k-m>1$, we can choose $r>0$
		sufficiently small such that
		\begin{align*}
			C_p r^{2k-m}\le\frac r2.
		\end{align*}
		Noticing that $r-z\ge r/2$ in $D_r$, we obtain
		\begin{align*}
			p(\tau-t)^{p-1}a_0
			&\le\frac r2(-b)
			\le(r-z)(-b).
		\end{align*}
		Thus
		\begin{align*}
			a_0p(\tau-t)^{p-1}-2b(z-r)
			\le(r-z)(-b)-2(r-z)(-b)	
			=-(r-z)(-b)<0.
		\end{align*}
		
		Now we choose $\zeta>2/r^2$.
		Since $r-z\ge r/2$ in $D_r$, we have
		\begin{align*}
			2-4\zeta(z-r)^2
			\le 2-\zeta r^2<0.
		\end{align*}
		Therefore, we conclude that
		\begin{align*}
			\mathscr L\psi<0
			\qquad\text{in }D_r.
		\end{align*}
		
		We now compare $W$ with $\psi$.
		Set $U=W-\varepsilon\psi$, where $\varepsilon>0$
		will be chosen below.
		
		The lower curved part of the parabolic boundary
		of $D_r$ is
		\begin{align*}
			\Gamma_0
			=\big\{(z,t)\in\overline{D_r}:
			Q(z,t)=r^2,\ 0<z\le r/2\big\}.
		\end{align*}
		Since $\psi=0$ on $\Gamma_0$ and $W>0$
		in $(0,z_0)\times(0,T)$, we have
		$U=W>0$ on $\Gamma_0$.
		
		The remaining lateral part is
		\begin{align*}
			\Gamma_1
			=\big\{(z,t)\in\overline{D_r}:z=r/2\big\}.
		\end{align*}
		Since $\Gamma_1$ is a compact subset of
		$(0,z_0)\times(0,T)$ and $W>0$ there,
		there exists $c_0>0$ such that
		\begin{align*}
			W\ge c_0>0
			\qquad\text{on }\Gamma_1.
		\end{align*}
		As $\psi$ is bounded there, we may choose
		$\varepsilon>0$ sufficiently small such that
		\begin{align*}
			w=W-\varepsilon\psi\ge0
			\qquad\text{on }\Gamma_1.
		\end{align*}
		
		Let $P_*=(0,\tau)$. Since $W>0$ in $D_r$ and
		$\psi(P)\to 0$ as $P\to P_*$, it follows that
		\begin{align*}
			\liminf_{\substack{P\to P_*\\
					P\in\overline{D_r}\setminus\{P_*\}}}
			w(P)\ge0.
		\end{align*}
		In addition, $w\ge0$ on $\Gamma_0\cup\Gamma_1$, and
		\begin{align*}
			\mathscr L w
			=F-\varepsilon\mathscr L\psi>0
			\qquad\text{in }D_r.
		\end{align*}
		Therefore, by the parabolic minimum principle, we conclude that
		\begin{align*}
			w=W-\varepsilon\psi\ge0
			\qquad\text{in }D_r.
		\end{align*}
		
		Letting $t \rightarrow\tau$, we obtain
		\begin{align*}
			W(z,\tau)
			\ge\varepsilon
			\left[
			e^{-\zeta(z-r)^2}
			-e^{-\zeta r^2}
			\right],
			\qquad 0<z<r/2.
		\end{align*}
		Therefore,
		\begin{align*}
			\liminf_{z\to0^+}\frac{W(z,\tau)}{z}
			\ge
			\varepsilon\lim_{z\to0^+}
			\frac{
				e^{-\zeta(z-r)^2}-e^{-\zeta r^2}
			}{z}
			=2\varepsilon\zeta r e^{-\zeta r^2}>0.
		\end{align*}
		This completes the proof.
	\end{proof}

	We next establish an $L^2$-estimate for the weighted tail averaging operator which is needed later.
	\begin{proposition}
		\label{lem:tail-averaging-L2}
		Let $R_0>0$, and assume that
		$\varrho_0(x)>0$ for $x\geq R_0$.
		For $f\in L^2(R_0,\infty)$, define
		\begin{align*}
			(\mathcal Tf)(x)
			=
			\frac{1}{H(x)}
			\int_x^\infty
			\varrho_0(s)f(s)\,ds.
		\end{align*}
		Assume that
		\begin{align}\label{tail ratio upper condition}
			\mathfrak r_0(x)
			\leq
			C_0\lambda_0(x),
			\qquad
			x\geq R_0,
		\end{align}
		for some positive constant $C_0$, where $H$ and
		$(\lambda_0,\mathfrak r_0)$ are defined by
		\begin{align}\label{H-lambda-tail notation partical lag}
			H(x)
			=
			\int_x^\infty
			\varrho_0 (\xi,t) d\xi,\qquad
			\lambda_0(x)
			=
			-\frac{\varrho_{0x}(x)}{\varrho_0(x)},
			\qquad
			\mathfrak r_0(x)
			=
			\frac{\varrho_0(x)}{H(x)}.
		\end{align}
		Then
		\begin{align}\label{tail averaging L2 estimate}
			\|\mathcal Tf\|_{L^2(R_0,\infty)}
			\leq
			C_0^{1/2}
			\|f\|_{L^2(R_0,\infty)}.
		\end{align}
	\end{proposition}
	\begin{proof}
		For each fixed $x\geq R_0$, H\"older inequality gives
		\begin{align*}
			|\mathcal Tf(x)|^2
			\leq
			\frac{1}{H(x)}
			\int_x^\infty
			\varrho_0(s)|f(s)|^2 ds.
		\end{align*}
		Integrating with respect to $x$ and using Tonelli theorem, we obtain
		\begin{align*}
			\int_{R_0}^\infty
			|\mathcal Tf(x)|^2 dx
			\leq
			\int_{R_0}^\infty
			\varrho_0(s)|f(s)|^2
			\left(
			\int_{R_0}^s\frac{dx}{H(x)}
			\right)ds.
		\end{align*}
		
		Define
		$\mathcal A(s)
		=
		\varrho_0(s)
		\int_{R_0}^s H(x)^{-1} dx$.
		Then $\mathcal A(R_0)=0$ and
		\begin{align*}
			\mathcal A'(s)
			=
			-\lambda_0(s)\mathcal A(s)
			+
			\mathfrak r_0(s).
		\end{align*}
		Using \eqref{tail ratio upper condition}, we have
		\begin{align*}
			\mathcal A'(s)
			+
			\lambda_0(s)\mathcal A(s)
			\leq
			C_0\lambda_0(s).
		\end{align*}
		Let
		$\Lambda(s)=\int_{R_0}^s\lambda_0(\xi) d\xi$.
		Multiplying the above inequality by $e^{\Lambda(s)}$ and integrating
		over $(R_0,s)$ yields
		\begin{align*}
			0\leq
			\mathcal A(s)
			\leq
			C_0
			\left(
			1-e^{-\Lambda(s)}
			\right)
			\leq
			C_0.
		\end{align*}
		Consequently,
		\begin{align*}
			\int_{R_0}^\infty
			|\mathcal Tf(x)|^2 dx
			\leq
			C_0
			\int_{R_0}^\infty
			|f(s)|^2 ds,
		\end{align*}
		which proves \eqref{tail averaging L2 estimate}.
	\end{proof}
	
	Finally, we give the proof of Theorem~\ref{thm:nonexistence-degenerate}.
	\paragraph{Proof of Theorem~\ref{thm:nonexistence-degenerate}}
	We argue by contradiction. Suppose that there exist $T>0$ and a
	regular solution $(\rho,u)$ to \eqref{eq:N_S_system}
	in $\mathbb R\times(0,T)$ satisfying
	\eqref{def:regular solution}.
	We divide the proof into several steps.
	
	\medskip
	\noindent
	\textbf{Step 1. Particle Lagrangian formulation.}
	
	Let $x$ be the Lagrangian coordinate and define the coordinate transform (so-called flow map) between $x$ and the Eulerian coordinate $y$ by $y=\eta(x,t)$, where $t=\tau$, satisfying
	\begin{equation}\label{eq:particle-flow}
		\begin{cases}
			\eta_t(x,t)=u(\eta(x,t),t),\\
			\eta(x,0)=x.
		\end{cases}
	\end{equation}	
	Denote
	\begin{align*}
		v(x,t):=u(\eta(x,t),t),\qquad
		\varrho(x,t):=\rho(\eta(x,t),t),\qquad
		\pi(x,t):=p(\eta(x,t),t)=\varrho^{\gamma}(x,t),
	\end{align*}
	and
	\begin{align*}
		J(x,t):=\eta_x(x,t),
	\end{align*}
	which is the Jacobian of $\eta(x,t)$.
	For a function $f$ and its particle Lagrangian counterpart $\tilde{f} = f\circ \eta$, where $f\circ\eta$ represent the composite function.
	Since $u\in L^2(0,T;H^2(\mathbb R))$, the one-dimensional
	Sobolev embedding gives $u$, $u_y\in L^1(0,T;L^\infty(\mathbb R))$. Differentiating \eqref{eq:particle-flow} with respect to $x$, we obtain
	\begin{align}
		J_t=(u_y\circ\eta)J=v_x,
		\qquad
		J(x,0)=1,
		\label{eq:J-equation}
	\end{align}
	and hence
	\begin{align*}
		J(x,t)
		=
		\exp\left\{
		\int_0^t u_y(\eta(x,s),s)\,ds
		\right\}.
	\end{align*}
	Therefore, there exists $C_{T}\geq 1$ such that
	\begin{align}\label{eq:J-positive-bounded}
		C_{T}^{-1}\leq J(x,t)\leq C_{T},
		\qquad
		x\in\mathbb R,\quad 0\leq t\leq T.
	\end{align}
	Moreover,
	\begin{align*}
		|\eta(x,t)-x|
		\leq
		\int_0^t\|u(\cdot,s)\|_{L^\infty}\,ds,
	\end{align*}
	so $\eta(\cdot,t)$ maps $\mathbb R$ onto $\mathbb R$ and is strictly
	increasing. In particular, we have
	\begin{align}\label{eq:L2-composition-equivalence}
		C_{T}^{-1}\|f(\cdot,t)\|_{L^2_y}^2
		\leq
		\|f(\eta(\cdot,t),t)\|_{L^2_x}^2
		\leq
		C_{T}\|f(\cdot,t)\|_{L^2_y}^2.
	\end{align}
	
	Then, in the particle Lagrangian coordinates, the system \eqref{eq:N_S_system} becomes
	\begin{align}\label{eq:particle}
		\begin{cases}
			J_t=v_x,\\
			\varrho_0v_t
			+
			\pi_x
			-
			\left(
			\frac{\mu(\varrho)}{J}v_x
			\right)_x
			=0.
		\end{cases}
	\end{align}
	Moreover, it yields that
	\begin{align}\label{Jvarrho=varrho0}
		J\varrho=\varrho_0
	\end{align}
	
	We next record the regularity inherited from the Eulerian solution.
	Differentiating \eqref{eq:J-equation} with respect to
	$x$ gives
	\begin{align*}
		J_{xt}
		&=
		(u_{yy}\circ\eta)J^2
		+
		(u_y\circ\eta)J_x.
	\end{align*}
	Since $u\in L^\infty(0,T;H^1(\mathbb R)) \cap L^2(0,T;H^2(\mathbb R))$, using \eqref{eq:J-positive-bounded},
	\eqref{eq:L2-composition-equivalence} and $\eqref{eq:particle}_1$, we have
	\begin{align}\label{eq:J-H2-regularity}
		J-1
		\in
		C([0,T];H^1(\mathbb R)).
	\end{align}
	For the velocity, the chain rule gives
	\begin{align*}
		v_x
		&=(u_y\circ\eta)J, \\
		v_{xx}
		&=(u_{yy}\circ\eta)J^2+(u_y\circ\eta)J_x.
	\end{align*}
	It follows that
	\begin{align}\label{eq:v-J regularity}
		v
		\in
		L^\infty(0,T;H^1(\mathbb R))
		\cap
		L^2(0,T;H^2(\mathbb R)),
		\qquad
		J_t=v_x
		\in
		L^\infty(0,T;L^2)
		\cap
		L^2(0,T;H^1).
	\end{align}
	
	Moreover, $v_t$ is the material derivative of the Eulerian velocity:
	\begin{align}
		v_t
		=
		(u_t+uu_y)\circ\eta.
		\label{eq:vt-formula}
	\end{align}
	Hence, by the assumed regularity of $u$ and $u_t$, we obtain
	\begin{align}\label{eq:vt regularity}
		v_t\in L^\infty(0,T;L^2(\mathbb R)).
	\end{align}
	Differentiating \eqref{eq:vt-formula} with respect to $x$, we have
	\begin{align*}
		v_{xt}
		=
		\left(
		u_{yt}+u_y^2+uu_{yy}
		\right)\circ\eta\,J.
	\end{align*}
	Using \eqref{eq:J-positive-bounded}, and
	$\rho^{\delta/2}u_{yt}\in L^\infty(0,T;L^2)$, we obtain
	\begin{align}
		\varrho_0^{\delta/2}v_{xt}
		\in
		L^2(0,T;L^2(\mathbb R)).
		\label{eq:weighted-vxt}
	\end{align}
	
	Let $K\subset \subset(R_0,\infty)$. Since $\varrho_0$ is strictly positive
	on $K$, \eqref{eq:weighted-vxt} yields that $v_{xt}\in L^2(0,T;L^2(K))$,
	and therefore $v_x\in C([0,T];L^2(K))$.

	Define the effective viscous flux in the particle
	coordinates by
	\begin{align}\label{eq:Lagrangian-effective-flux-step2}
		G
		:=
		\frac{\mu(\varrho)}{J}v_x
		-
		\pi.
	\end{align}
	Equation $\eqref{eq:particle}_2$ is equivalently
	\begin{align}\label{eq:Gx-step2}
		G_x=\varrho_0v_t.
	\end{align}
	Since $\varrho_0\in L^1(\mathbb R) \cap L^{\infty}(\mathbb{R})$,
	\eqref{eq:v-J regularity} and \eqref{eq:vt regularity} imply that
	\begin{align}
		G\in L^{\infty}(0,T;H^1(\mathbb{R})).
		\label{eq:G-local-continuity}
	\end{align}
	Then differentiating \eqref{eq:Lagrangian-effective-flux-step2} with respect to $t$ yields that
	\begin{align*}
		G_t = -(1+\delta) \frac{\varrho^{\delta}_0 v^2_x}{J^{2+\delta}} + \frac{\varrho^{\delta}_0v_{xt}}{J^{1+\delta}} + \gamma \frac{\varrho^{\gamma}_0 v_x}{J^{\gamma+1}},
	\end{align*}
	which implies that $G_t \in L^2(0,T;L^2(\mathbb{R}))$.
	Then we obtain
	\begin{align}\label{eq:G regularity}
		G \in C([0,T];L^2(\mathbb{R})\cap C_0(\mathbb{R})),
	\end{align}
	where $C_0(\mathbb{R})$ denotes the space of continuous
	functions vanishing at infinity.
	By \eqref{eq:Lagrangian-effective-flux-step2}, we have $v_x = \frac{J(G+\pi)}{\mu(\varrho)}$, combing with \eqref{rho0 regularity}, \eqref{eq:J-H2-regularity} and $\varrho_0$ is strictly positive on $K$, which gives
	\begin{align}
		v_x\in C([0,T];C(K)).
		\label{eq:vx-C-continuity}
	\end{align}

	Thus, the particle Lagrangian variables satisfy
	\begin{align}\label{Lagrangian variables regularity}
		\begin{cases}
			&0<C_{T}^{-1}\leq J\leq C_{T},
			\qquad
			J-1 \in C([0,T];H^1(\mathbb R)), \\
			&v\in L^\infty(0,T;H^1(\mathbb R))
			\cap L^2(0,T;H^2(\mathbb R)),
			\qquad
			v_t\in L^\infty(0,T;L^2(\mathbb R)), \\
			&J_t=v_x\in L^\infty(0,T;L^2(\mathbb R))
			\cap L^2(0,T;H^1(\mathbb R)),
			\qquad
			\varrho_0^{\delta/2}v_{xt}
			\in L^2(0,T;L^2(\mathbb R)).
		\end{cases}
	\end{align}

	\medskip
	\noindent
	\textbf{Step 2. Positivity of the cumulative momentum.}
	
	Since $\eta(x,0)=x$, the particle label $x$ coincides with the
	initial Eulerian position. Hence the quantities defined in terms of
	the initial data in the statement of the theorem are naturally
	identified with their particle-coordinate counterparts. In
	particular, since
	$\varrho_0(x)=\rho_0(x)$ and $v_0(x)=u_0(x)$, we write
	\begin{align*}
		H(x) &= \int_x^\infty \varrho_0(\xi)\,d\xi, \quad \mathfrak r_0(x) = \frac{\varrho_0(x)}{H(x)},\\
		\lambda_0(x) &= -\frac{\varrho_{0x}(x)}{\varrho_0(x)},
		\quad \mathcal M_0(x)= \int_x^\infty \varrho_0(\xi)v_0(\xi)\,d\xi.
	\end{align*}
	We keep the same notation
	$H$, $\lambda_0$, $\mathfrak r_0$, and $\mathcal M_0$
	throughout the proof. Accordingly, the assumptions imposed on these
	quantities in the statement of the theorem remain valid with the
	particle label $x$ in place of the initial Eulerian variable $y$.
	
	Define the right cumulative momentum and its normalized form by
	\begin{align*}
		\mathcal M(x,t)
		:=
		\int_x^\infty
		\varrho_0(\xi)v(\xi,t)\,d\xi,
		\qquad
		\Phi(x,t)
		:=
		\frac{\mathcal M(x,t)}{H(x)}.
	\end{align*}
	By H\"older's inequality, we have
	\begin{align*}
		|\mathcal{M}(x,t)| \leq H(x)^{\frac{1}{2}} \| \sqrt{\varrho_0} v(t) \|_{2}.
	\end{align*}
	Thus, we obtain
	\begin{align}\label{M limit}
		\lim_{x\to \infty} \sup_{0\leq t\leq T}
		|\mathcal M(x,t)| =0
	\end{align}

	By \eqref{eq:G regularity}, integrating \eqref{eq:Gx-step2} over
	$(x,\infty)$ therefore gives
	\begin{align}\label{eq:Mt-G}
		\mathcal M_t(x,t)=-G(x,t).
	\end{align}
	
	On the other hand, by $\mathcal M_x=-\varrho_0v$, $v=-\frac{\mathcal M_x}{\varrho_0}$ and \eqref{eq:Mt-G},
	we obtain
	\begin{align}
		\mathcal M_t
		-
		\frac{\mu(\varrho)}{J\varrho_0}
		\mathcal M_{xx}
		+ \frac{\mu(\varrho) \varrho_{0x}}{J\varrho^2_0} \mathcal M_x
		=
		\pi
		=
		\frac{\varrho_0^\gamma}{J^\gamma}
		>0.
		\label{eq:M-equation-particle}
	\end{align}
	On every compact interval $K\subset \subset (R_0,\infty)$, the initial density has a positive lower bound. Hence, by \eqref{rho0 regularity}, \eqref{eq:Lagrangian-effective-flux-step2}, \eqref{Lagrangian variables regularity}, $\mathcal{M}_x = -\varrho_0 v$, $\mathcal{M}_{xx} = -\varrho_{0x} v -\varrho_0 v_x$ and $\mathcal{M}_t =-G$, we obtain
	\begin{align}\label{M regularity}
		\mathcal{M}
		\in
		C_{\rm loc}^{2,1}
		\bigl((R_0,\infty)\times(0,T_1)\bigr).
	\end{align}
	
	We next show that there exist some $R>R_0$ and $T_*\in(0,T)$ such that
	\begin{align}
		\mathcal M(R,t)>0,
		\qquad
		0<t\leq T_*.
		\label{eq:M-R1-positive}
	\end{align}
	If $\mathcal M_0$ is not identically zero on $[R_0,\infty)$, then \eqref{initial right tail momentum sign} allows us to choose $R>R_0$ such that $\mathcal M_0(R)>0$. Thus, by the continuity of $\mathcal M(R,\cdot)$, there exists $T_* \in (0,T]$ sucht $\mathcal M(R,t)>0$ for $0\leq t \leq T_*$.
	
	If $\mathcal M_0 \equiv 0$, then we have $\mathcal{M}_{0x} = - \varrho_0 v_0 =0$. By $\varrho_0(x) >0$, $x \geq R$, we have $v_0=0$ on $[R_0,\infty)$. Then choosing any $R>R_0$, we have $v_{0x}(R)=0$, and we obtain
	\begin{align*}
		\mathcal{M}_t(R,0) = -G_0(R) =\varrho^{\gamma}(R) >0.
	\end{align*}
	Since $\mathcal{M}_t(R,\cdot)=-G(R,\cdot)$ is continuous, there exists $T_* \in (0,T]$ such that $\mathcal{M}(R,t)>0$ for $0<t\leq T_*$.
	
	We next prove
	\begin{align}\label{eq:Phi-positive-particle}
		\mathcal{M}(x,t) >0,\qquad x>R,\quad 0<t<T_*.
	\end{align}
	Fix $X>R$. Since $\varrho_0$ is strictly positive on $[R,X]$, \eqref{eq:M-equation-particle} is uniformly parabolic on $[R,X] \times [0,T_*]$.
	
	Set $\delta_X = \max_{0\leq t\leq T_*}(-\mathcal{M}(X,t))_+$. By \eqref{M limit}, we have $\delta_X \to 0$ as $X \to +\infty$. The function $\mathcal{M}+\delta_{X}$ is non-negative on the parabolic boundary of $(R,X) \times (0,T_*]$. Hence the weak maximum principle gives $\mathcal{M}+\delta_X \geq 0$. Letting $X \to +\infty$, we obtain $\mathcal{M}(x,t) \geq 0$ for $(x,t) \in (R,\infty) \times [0,T_*]$. 
	If $\mathcal{M}$ vanished at some $(x_*,t_*) \in (R,\infty)$, then this point would be an interior minimum. Hence $\mathcal{M}_t=\mathcal{M}_x=0$ and $\mathcal{M}_{xx} \geq 0$ at $(x_*,t_*)$. The left-hand side of \eqref{eq:M-equation-particle} would be non-positive, whereas $\pi(x_*,t_*)>0$, which is a contradiction. This proves \eqref{eq:Phi-positive-particle}.

	Finally, since $H_x=-\varrho_0$, $\mathcal M=H\Phi$ and \eqref{eq:M-equation-particle}, a direct calculation gives
	\begin{align}
		\Phi_t
		-
		\frac{\mu(\varrho)}{J\varrho_0}
		\left(
		\Phi_{xx}-d_0\Phi_x
		\right)
		=
		\frac{\varrho_0^\gamma}{HJ^\gamma}
		>0,
		\label{eq:Phi-equation-particle}
	\end{align}
	where $d_0(x)=2\mathfrak{r}_0(x)-\lambda_0(x)$.
	
	\medskip
	\noindent
	\textbf{Step 3. Compactification of the far-field vacuum boundary.\\}

	Define
	\begin{align}\label{compactification coordinate}
		z=z(x):=x^{-1/2},
		\qquad
		\mathfrak a(x):=\frac{1}{2x^{3/2}}.
	\end{align}
	Then
	\begin{align*}
		z_x=-\mathfrak a<0,
		\qquad
		\mathfrak a_x=-\frac{3}{4x^{5/2}}<0.
	\end{align*}
	Hence $z(x)$ is strictly decreasing and $z(x) \to 0$ as $x\to +\infty$. It therefore maps $[R,\infty)$ bijectively  onto $(0,z_R]$, where $z_R=z(R)$. Let $x=x(z)$ denote its inverse.
	
	Furthermore, we have $z(x) = x^{-\frac{1}{2}}$, and hence
	\begin{align}\label{ZnotinL2}
		z(x) \notin L^2(R,\infty).
	\end{align}
	
	Define $W(z,t):=\Phi(x(z),t)$. It follows from \eqref{eq:Phi-equation-particle} that
	\begin{align}\label{eq:W-equation-particle}
		-W_{zz}
		+
		A(z,t)W_t
		+
		B(z)W_z
		=
		F(z,t)>0,
	\end{align}
	where
	\begin{align*}
		A(z,t)
		:=
		\frac{J\varrho_0}{\mu(\varrho) \mathfrak{a}^2},
		\qquad
		B(z)
		:=
		\frac{\mathfrak{a}_x -d_0 \mathfrak{a}}{\mathfrak{a}^2},
		\qquad
		F(z,t)
		:=
		A(z,t)\frac{\pi}{H}.
	\end{align*}
	
	By \eqref{compactification coordinate}, we have
	\begin{align*}
		\frac{A(z,t)z^m}{-B(z)}
		&=
		4J(x,t)^{1+\delta}
		\frac{
			x^{\frac{5-m}{2}}
			\varrho_0(x)^{1-\delta}
		}{
			3+2xd_0(x)
		},
	\end{align*}
	where $0<m<1$.
	Hence, by \eqref{eq:assumption-singular-Hopf} and \eqref{eq:J-positive-bounded}, we obtain
	\begin{align*}
		A(z,t)z^m
		\leq
		C\bigl(-B(z)\bigr)
	\end{align*}
	for all sufficiently small $z>0$ and $0<t\leq T_*$.
	
	By \eqref{M regularity} and the regularity of the coordinate transformation imply
	\begin{align}\label{eq:W regularity}
		W \in C^{2,1}_{loc}((0,z_R) \times (0,T_*)).
	\end{align}
	Thus, Proposition \ref{lem:hopf}, together with \eqref{eq:Phi-positive-particle} and \eqref{eq:W regularity}, yields for every $\tau\in(0,T_*)$,
	\begin{align*}
		\liminf_{z\to0^+}
		\frac{W(z,\tau)}{z}
		>0.
	\end{align*}
	Equivalently, for every $\tau\in(0,T_*)$, there exist
	$c_\tau>0$ and $x_\tau>R$ such that
	\begin{align}
		\frac{\mathcal{M}(x,\tau)}{H(x)}
		\geq
		c_\tau z(x)
		=c_\tau x^{-\frac{1}{2}},
		\qquad
		x\geq x_\tau.
		\label{eq:Phi-lower-bound}
	\end{align}
	
	\medskip
	\noindent
	\textbf{Step 4. Contradiction with the $L^2$-integrability
		of the velocity.}
	
	Fix any $\tau\in(0,T_*)$. By Step~1, we obtain
	$v(\cdot,\tau)\in L^2(\mathbb R).$
	By \eqref{tail regularity comparison} and Proposition \ref{lem:tail-averaging-L2}, we obtain
	\begin{align}
		\frac{\mathcal{M}(\cdot,,\tau)}{H(\cdot)} = \mathcal{T}(v(\tau)) \in L^2(R,\infty).
		\label{eq:Phi-L2-Hardy}
	\end{align}
	On the other hand, by \eqref{ZnotinL2} and \eqref{eq:Phi-lower-bound}, we conclude that $\frac{\mathcal{M}(\cdot,\tau)}{H(\cdot)} \notin L^2(R,\infty)$,
	which contradicts \eqref{eq:Phi-L2-Hardy}.
	
	The proof of Theorem \ref{thm:nonexistence-degenerate} is finished.
	\qed

	{\bf Acknowledgements}
	Q. Jiu was partially supported by the National Natural Science Foundation of China (No. 12671278).


\begin{thebibliography}{99}
		
		\bibitem{BreschDesjardins2003}
		Bresch, D., Desjardins, B., \emph{Existence of global weak solutions for a 2D viscous shallow water equations and convergence to the quasi-geostrophic model}, Comm. Math. Phys. \textbf{238} (2003), no. 1-2, 211--223.
		
		\bibitem{MR2296806}
		Bresch, D., Desjardins, B., G\'erard-Varet, D., \emph{On compressible Navier-Stokes equations with density dependent viscosities in bounded domains}, J. Math. Pures Appl. (9) \textbf{87} (2007), 227--235.
		
		\bibitem{BreschDesjardinsLin2003}
		Bresch, D., Desjardins, B., Lin, C.-K., \emph{On some compressible fluid models: Korteweg, lubrification, and shallow water systems}, Comm. Partial Differential Equations \textbf{28} (2003), 843--868.
		
		\bibitem{MR3961293}
		Bresch, D., Gisclon, M., Lacroix-Violet, I., \emph{On Navier-Stokes-Korteweg and Euler-Korteweg systems: application to quantum fluids models}, Arch. Ration. Mech. Anal. \textbf{233} (2019), no. 3, 975--1025.
		
		\bibitem{MR4404790}
		Bresch, D., Vasseur, A. F., Yu, C., \emph{Global existence of entropy-weak solutions to the compressible Navier-Stokes equations with non-linear density dependent viscosities}, J. Eur. Math. Soc. (JEMS) \textbf{24} (2022), no. 5, 1791--1837.

		
		\bibitem{MR4105353}
		Burtea, C., Haspot, B., \emph{New effective pressure and existence of global strong solution for compressible Navier-Stokes equations with general viscosity coefficient in one dimension}, Nonlinearity \textbf{33} (2020), no. 5, 2077--2105.
		
		\bibitem{MR2331352}
		Calgaro, C., Coulombel, J.-F., Goudon, T. (eds.), \emph{Analysis and simulation of fluid dynamics}, Advances in Mathematical Fluid Mechanics, Birkh\"auser Verlag, Basel, 2007.
		
		\bibitem{MR4466662}
		Cao, Y., Li, H., Zhu, S., \emph{Global regular solutions for one-dimensional degenerate compressible Navier-Stokes equations with large data and far field vacuum}, SIAM J. Math. Anal. \textbf{54} (2022), no. 4, 4658--4694.
		
		\bibitem{ChenMiaoZhang2010}
		Chen, Q., Miao, C., Zhang, Z.,
		\emph{Global well-posedness for compressible Navier-Stokes equations with highly oscillating initial velocity},
		Comm. Pure Appl. Math. \textbf{63} (2010), no. 9, 1173--1224.
		
		\bibitem{MR2038120}
		Cho, Y., Choe, H. J., Kim, H., \emph{Unique solvability of the initial boundary value problems for compressible viscous fluids}, J. Math. Pures Appl. (9) \textbf{83} (2004), no. 2, 243--275.
		
		\bibitem{MR2223483}
		Cho, Y., Kim, H., \emph{On classical solutions of the compressible Navier-Stokes equations with nonnegative initial densities}, Manuscripta Math. \textbf{120} (2006), no. 1, 91--129.
		
		\bibitem{MR4049919}
		Constantin, P., Drivas, T. D., Nguyen, H. Q., Pasqualotto, F., \emph{Compressible fluids and active potentials}, Ann. Inst. H. Poincar\'e{} C Anal. Non Lin\'eaire \textbf{37} (2020), no. 1, 145--180.
		
		\bibitem{Danchin2000}
		Danchin, R.,
		\emph{Global existence in critical spaces for compressible Navier-Stokes equations},
		Invent. Math. \textbf{141} (2000), no. 3, 579--614.
		
		\bibitem{MR3114203}
		Dou, C., Jiu, Q., \emph{On one-dimensional compressible Navier-Stokes equations with degenerate viscosity and constant state at far fields}, J. Math. Phys. \textbf{54} (2013), no. 7, 071504, 22 pp.
		
		\bibitem{FeireislNovotnyPetzeltova2001}
		Feireisl, E., Novotn\'y, A., Petzeltov\'a, H.,
		\emph{On the existence of globally defined weak solutions to the Navier-Stokes equations},
		J. Math. Fluid Mech. \textbf{3} (2001), no. 4, 358--392.
		
		\bibitem{MR2463800}
		Guo, Z., Jiang, S., Xie, F., \emph{Global existence and asymptotic behavior of weak solutions to the 1D compressible Navier-Stokes equations with degenerate viscosity coefficient}, Asymptot. Anal. \textbf{60} (2008), no. 1-2, 101--123.
		
		\bibitem{MR2377283}
		Guo, Z., Jiu, Q., Xin, Z., \emph{Spherically symmetric isentropic compressible flows with density-dependent viscosity coefficients}, SIAM J. Math. Anal. \textbf{39} (2008), no. 5, 1402--1427.
		
		\bibitem{Haspot2011}
		Haspot, B.,
		\emph{Existence of global strong solutions in critical spaces for barotropic viscous fluids},
		Arch. Ration. Mech. Anal. \textbf{202} (2011), no. 2, 427--460.
		
		\bibitem{MR3867213}
		Haspot, B., \emph{Existence of global strong solution for the compressible Navier-Stokes equations with degenerate viscosity coefficients in 1D}, Math. Nachr. \textbf{291} (2018), no. 14-15, 2188--2203.
		
		\bibitem{HuangLi2018ARMA}
		Huang, X., Li, J.,
		\emph{Global classical and weak solutions to the three-dimensional full compressible Navier-Stokes system with vacuum and large oscillations},
		Arch. Ration. Mech. Anal. \textbf{227} (2018), no. 3, 995--1059.
		
		\bibitem{MR4429416}
		Huang, X., Li, J., \emph{Global well-posedness of classical solutions to the Cauchy problem of two-dimensional barotropic compressible Navier-Stokes system with vacuum and large initial data}, SIAM J. Math. Anal. \textbf{54} (2022), no. 3, 3192--3214.
		
		\bibitem{MR2877344}
		Huang, X., Li, J., Xin, Z., \emph{Global well-posedness of classical solutions with large oscillations and vacuum to the three-dimensional isentropic compressible Navier-Stokes equations}, Comm. Pure Appl. Math. \textbf{65} (2012), no. 4, 549--585.
		
		\bibitem{MR2254008}
		Jiang, S., Xin, Z., Zhang, P., \emph{Global weak solutions to 1D compressible isentropic Navier-Stokes equations with density-dependent viscosity}, Methods Appl. Anal. \textbf{12} (2005), no. 3, 239--251.
		
		\bibitem{JiangZhang2001}
		Jiang, S., Zhang, P.,
		\emph{On spherically symmetric solutions of the compressible isentropic Navier-Stokes equations},
		Comm. Math. Phys. \textbf{215} (2001), no. 3, 559--581.
		
		
		\bibitem{MR3360663}
		Jiu, Q., Wang, Y., Xin, Z., \emph{Remarks on blow-up of smooth solutions to the compressible fluid with constant and degenerate viscosities}, J. Differential Equations \textbf{259} (2015), 1211--1233.
		
		\bibitem{MR2393280}
		Jiu, Q., Xin, Z., \emph{The Cauchy problem for 1D compressible flows with density-dependent viscosity coefficients}, Kinet. Relat. Models \textbf{1} (2008), no. 2, 313--330.
		
		\bibitem{JiuZhang2026}
		Jiu, Q., Zhang, Q., \emph{Global Strong Solutions to the Cauchy Problem of One-Dimensional Isentropic Compressible Navier--Stokes Equations with Far-Field Vacuum}, Preprint, 2026.
		
		\bibitem{Kanel1968}
		Kanel', Ja. I.,
		\emph{A model system of equations for the one-dimensional motion of a gas},
		Differencial'nye Uravnenija \textbf{4} (1968), 721--734.
		
		\bibitem{MR4113341}
		Kang, M.-J., Vasseur, A. F., \emph{Global smooth solutions for 1D barotropic Navier-Stokes equations with a large class of degenerate viscosities}, J. Nonlinear Sci. \textbf{30} (2020), no. 4, 1703--1721.
		
		\bibitem{MR637519}
		Kawashima, S., Nishida, T., \emph{Global solutions to the initial value problem for the equations of one-dimensional motion of viscous polytropic gases}, J. Math. Kyoto Univ. \textbf{21} (1981), no. 4, 825--837.
		
		\bibitem{MR468593}
		Kazhikhov, A. V., Shelukhin, V. V., \emph{Unique global solution with respect to time of initial-boundary value problems for one-dimensional equations of a viscous gas}, J. Appl. Math. Mech. \textbf{41} (1977), no. 2, 273--282.
		
		\bibitem{MR2549148}
		Li, H., Li, J., Xin, Z., \emph{Vacuum problem of one-dimensional compressible Navier-Stokes equations}, Hyperbolic problems: theory, numerics, applications, Springer, Berlin, 2008, 161--172.
		
		\bibitem{MR3925527}
		Li, H., Wang, Y., Xin, Z., \emph{Non-existence of classical solutions with finite energy to the Cauchy problem of the compressible Navier-Stokes equations}, Arch. Ration. Mech. Anal. \textbf{232} (2019), 557--602.
		
		\bibitem{MR4896353}
		Li, J., Li, L., \emph{On local strong solutions to the Cauchy problem of 3D isentropic compressible Navier-Stokes equations with degenerate viscosities and far field vacuum}, J. Differential Equations \textbf{435} (2025), Paper No. 113338, 37 pp.
		
		\bibitem{LiXin2015}
		Li, J., Xin, Z., \emph{Global Existence of Weak Solutions to the Barotropic Compressible Navier-Stokes Flows with Degenerate Viscosities}, arXiv preprint, arXiv:1504.06826, 2015.
		
		
		\bibitem{LiXin2020}
		Li, J., Xin, Z., \emph{Entropy bounded solutions to the one-dimensional compressible Navier--Stokes equations with zero heat conduction and far field vacuum}, Adv. Math. \textbf{361} (2020), 106923, 50 pp.
		
		\bibitem{LiXin2022}
		Li, J., Xin, Z., \emph{Entropy-bounded solutions to the one-dimensional heat conductive compressible Navier--Stokes equations with far field vacuum}, Comm. Pure Appl. Math. \textbf{75} (2022), no. 11, 2393--2445.
		
		
		\bibitem{LiXin2024}
		Li, J., Xin, Z., \emph{Instantaneous unboundedness of the entropy and uniform positivity of the temperature for the compressible Navier--Stokes equations with fast decay density}, SIAM J. Math. Anal. \textbf{56} (2024), no. 3, 3004--3041.
		
		\bibitem{MR4333113}
		Li, M., Yao, Z., Yu, R., \emph{Non-existence of global classical solutions to barotropic compressible Navier-Stokes equations with degenerate viscosity and vacuum}, J. Differential Equations \textbf{306} (2022).
		
		\bibitem{MR4011697}
		Li, Y., Pan, R., Zhu, S., \emph{On classical solutions for viscous polytropic fluids with degenerate viscosities and vacuum}, Arch. Ration. Mech. Anal. \textbf{234} (2019), no. 3, 1281--1334.
		
		
		
		
		\bibitem{Lions1998}
		Lions, P.-L., \emph{Mathematical Topics in Fluid Mechanics: Compressible Models}, Vol. 2, Oxford University Press, New York, 1998.
		
		
		\bibitem{MR1485360}
		Liu, T.-P., Xin, Z., Yang, T., \emph{Vacuum states for compressible flow}, Discrete Contin. Dynam. Systems \textbf{4} (1998), no. 1, 1--32.
		
		\bibitem{MR1766564}
		Luo, T., Xin, Z., Yang, T., \emph{Interface behavior of compressible Navier-Stokes equations with vacuum}, SIAM J. Math. Anal. \textbf{31} (2000), no. 6, 1175--1191.
		
		\bibitem{MR564670}
		Matsumura, A., Nishida, T., \emph{The initial value problem for the equations of motion of viscous and heat-conductive gases}, J. Math. Kyoto Univ. \textbf{20} (1980), no. 1, 67--104.
		
		\bibitem{MR2368905}
		Mellet, A., Vasseur, A., \emph{Existence and uniqueness of global strong solutions for one-dimensional compressible Navier-Stokes equations}, SIAM J. Math. Anal. \textbf{39} (2007/08), no. 4, 1344--1365.
		
		\bibitem{Nash1962}
		Nash, J., \emph{Le probleme de Cauchy pour les \'equations diff\'erentielles d'un fluide g\'en\'eral}, Bull. Soc. Math. France \textbf{90} (1962), 487--491.
		
		\bibitem{Serrin1959}
		Serrin, J., \emph{On the uniqueness of compressible fluid motion}, Arch. Ration. Mech. Anal. \textbf{3} (1959), 271--288.
		
		\bibitem{MR1375428}
		Vaigant, V. A., and Kazhikhov, A. V., \emph{On the existence of global solutions of two-dimensional Navier-Stokes equations of a compressible viscous fluid}, Sibirsk. Mat. Zh. \textbf{36} (1995), no. 6, 1283--1316.
		
		\bibitem{MR3573976}
		Vasseur, A. F., Yu, C., \emph{Existence of global weak solutions for 3D degenerate compressible Navier-Stokes equations}, Invent. Math. \textbf{206} (2016), no. 3, 935--974.
		
		
		\bibitem{Wen2025Scaling}
		Wen, H.,
		\emph{Global wellposedness of compressible Navier-Stokes equations with vacuum and smallness on scaling invariant quantity in $\mathbb{R}^3$},
		Adv. Math. \textbf{482} (2025), Paper No. 110628, 32 pp.
		
		\bibitem{WenZhu2017SIAM}
		Wen, H., Zhu, C.,
		\emph{Global solutions to the three-dimensional full compressible Navier-Stokes equations with vacuum at infinity in some classes of large data},
		SIAM J. Math. Anal. \textbf{49} (2017), no. 1, 162--221.
		
		\bibitem{MR1488513}
		Xin, Z., \emph{Blowup of smooth solutions to the compressible Navier-Stokes equation with compact density}, Comm. Pure Appl. Math. \textbf{51} (1998), 229--240.
		
		\bibitem{MR3063918}
		Xin, Z., Yan, W., \emph{On blowup of classical solutions to the compressible Navier-Stokes equations}, Comm. Math. Phys. \textbf{321} (2013), 529--541.
		
		\bibitem{MR4340224}
		Xin, Z., Zhu, S., \emph{Global well-posedness of regular solutions to the three-dimensional isentropic compressible Navier-Stokes equations with degenerate viscosities and vacuum}, Adv. Math. \textbf{393} (2021), Paper No. 108072, 69 pp.
		
		\bibitem{XinZhu2021}
		Xin, Z., Zhu, S., \emph{Well-posedness of three-dimensional isentropic compressible Navier-Stokes equations with degenerate viscosities and far field vacuum}, J. Math. Pures Appl. \textbf{152} (2021), 94--144.
		
		\bibitem{MR1929151}
		Yang, T., Zhao, H., \emph{A vacuum problem for the one-dimensional compressible Navier-Stokes equations with density-dependent viscosity}, J. Differential Equations \textbf{184} (2002), no. 1, 163--184.
		
		\bibitem{MR1936794}
		Yang, T., Zhu, C., \emph{Compressible Navier-Stokes equations with degenerate viscosity coefficient and vacuum}, Comm. Math. Phys. \textbf{230} (2002), no. 2, 329--363.
		
		\bibitem{MR2259332}
		Zhang, T., Fang, D., \emph{Global behavior of compressible Navier-Stokes equations with a degenerate viscosity coefficient}, Arch. Ration. Mech. Anal. \textbf{182} (2006), no. 2, 223--253.
		
	\end{thebibliography}
\end{document}